\documentclass[a4paper,11pt]{article}
\usepackage{amssymb}
\usepackage{latexsym}
\usepackage{amsthm}
\usepackage[reqno]{amsmath}
\usepackage{xcolor}
\usepackage[
    unicode=true,
    bookmarks=true,
    bookmarksopen=true,
    bookmarksopenlevel=2,
    bookmarksnumbered=true,
    bookmarksdepth=2,
    colorlinks=true,
    linkcolor=blue,
    citecolor=blue,
    urlcolor=blue
]{hyperref}

\newtheorem{theorem}{Theorem}[section]
\newtheorem{proposition}[theorem]{Proposition}
\newtheorem{lemma}[theorem]{Lemma}
\newtheorem{corollary}[theorem]{Corollary}

\numberwithin{equation}{section}
\allowdisplaybreaks[1]

\begin{document}
\title{Asymptotic behavior of solutions to the Cauchy problem for the 3-D Euler equations with space-dependent damping}
\author{
Zhong Tan$^{1}$,\quad
Lingda Xu$^{2}$,\quad
Xindan Zhou$^{1}$%\thanks{Corresponding author: Xindan Zhou.\newline
%\textit{E-mail addresses:} tan85@xmu.edu.cn (Z. Tan),
%lingdaxu@cuhk.edu.hk (L. Xu),
%zhouxindan@126.com (X. Zhou).}
\\[1ex]
\emph{\small $^{1}$School of Mathematical Sciences, Xiamen University, Xiamen 361005, Fujian, China}\\
\emph{\small $^{2}$Department of Mathematics, The Chinese University of Hong Kong, Shatin, Hong Kong, China}
}
\date{}
\maketitle

\begin{abstract}
We investigate the global existence and large-time asymptotic behavior of classical solutions to the Cauchy problem for the three-dimensional isentropic compressible Euler equations in Eulerian coordinates with a space-dependent damping coefficient whose deviation from a positive constant is compactly supported. Without imposing any smallness condition on the spatial variation of the damping coefficient or its derivatives, we first construct an exact planar Euler wave connecting two nearby constant far-field states by introducing an adapted harmonic coordinate transformation, a mass-balancing phase shift, and a scalar hyperbolic correction. We then prove that this exact planar Euler wave is globally asymptotically stable under small three-dimensional perturbations in $H^s(\mathbb{R}^3)$ ($s\ge 4$), and that the three-dimensional density converges uniformly to a deformed planar diffusion profile governed by the inhomogeneous Darcy law. Furthermore, under the sole additional assumption that the initial density perturbation belongs to $\dot{H}^{-1}$, we introduce an elliptic potential method adapted to the variable-coefficient medium and establish algebraic decay of order $(1+t)^{-1/2}$ for the perturbation in $H^s(\mathbb{R}^3)$.
\end{abstract}

\par\indent\textbf{Key words.} Compressible Euler equations, Space-dependent damping, Nonlinear diffusion wave, Darcy's law, Global stability, Algebraic decay rates.
\par\indent\textbf{2020 Mathematics Subject Classification.} 35Q31, 35L65, 35B40, 76N10, 76S05.

\section{Introduction}\label{sec:main}

\subsection{Background and motivation}\label{subsec:intro-background}

We consider the Cauchy problem for the three-dimensional isentropic compressible Euler equations with space-dependent damping:
\begin{equation}\label{Euler}
\left\{
\begin{aligned}
&\rho_t+\operatorname{div}(\rho u)=0,
\qquad (t,x)\in\mathbb{R}_+\times\mathbb{R}^3,\\
&(\rho u)_t+\operatorname{div}(\rho u\otimes u)
+\nabla p(\rho)=-a(x_1)\rho u,\\
&(\rho,u)(0,x)=(\rho_0,u_0)(x),
\end{aligned}
\right.
\end{equation}
where $x=(x_1,x')$, with $x_1\in\mathbb{R}$ denoting the longitudinal spatial variable and $x'=(x_2,x_3)\in\mathbb{R}^2$ the transverse variables. Here $\rho>0$ and $u=(u_1,u_2,u_3)$ represent the fluid density and velocity, respectively, $p(\rho)$ is the barotropic pressure, and $a(x_1)>0$ is a spatially inhomogeneous friction coefficient prescribed in the fixed Eulerian frame. Physically, system \eqref{Euler} models compressible gas flow through a layered porous medium whose resistance varies along the primary flow direction. We are interested in the global well-posedness and large-time asymptotic behavior of classical solutions to \eqref{Euler} when the initial data approach distinct constant equilibrium states $(\rho_\pm,0)$ as $x_1\to\pm\infty$.

In the absence of damping, smooth solutions to the compressible Euler equations generally develop shock singularities in finite time even for arbitrarily small, smooth initial perturbations of a constant state; see Lax \cite{Lax1964}, Sideris \cite{Sideris1985}, Christodoulou \cite{Christodoulou2007}, and Dafermos \cite{Dafermos2016}. When linear frictional damping is present, the dissipation suppresses wave steepening for small-amplitude perturbations while inducing a large-time diffusive relaxation: the momentum balance formally reduces to Darcy's law, and the conservation of mass yields a porous medium-type diffusion equation for the density.

The mathematical theory of damped quasilinear hyperbolic equations was initiated by Matsumura \cite{Matsumura1977}. For the one-dimensional compressible Euler system with constant damping, Marcati and Milani \cite{MarcatiMilani1990} justified the diffusive relaxation limit toward Darcy's law via compensated compactness, and Lattanzio and Tzavaras \cite{LattanzioTzavaras2013} established relative entropy bounds in the diffusive scaling. When the far-field densities $\rho_-$ and $\rho_+$ are distinct, Hsiao and Liu \cite{HsiaoLiu1992} proved that classical solutions to the one-dimensional damped $p$-system converge time-asymptotically to self-similar nonlinear diffusion waves of the porous medium equation. Subsequent studies in one space dimension refined the $L^2$ energy method to obtain sharper decay rates \cite{Nishihara1996}, constructed approximate Green functions to establish optimal $L^p$ convergence rates \cite{NishiharaWangYang2000}, and identified the best asymptotic profile by selecting the diffusive initial data from the hyperbolic system \cite{Mei2010}. Extensions to non-isentropic flows and vacuum states with convergence to Barenblatt solutions can be found in \cite{HsiaoLuo1996,HuangPan2003,HuangMarcatiPan2005}. Eiter and Schindler \cite{EiterSchindler2026} studied asymptotic self-similarity through parabolic scaling and relative entropy for one-dimensional weak solutions and multidimensional energy-variational solutions, a different solution framework from the classical perturbations considered here.

In multiple space dimensions, the presence of vorticity and transverse wave propagation introduces additional analytical challenges. For constant damping around a uniform state, Wang and Yang \cite{WangYang2001} obtained pointwise decay estimates via Green's functions, and Sideris, Thomases, and Wang \cite{SiderisThomasesWang2003} established global existence and $L^2$ decay in $\mathbb{R}^3$, showing that the rotational part of the velocity decays exponentially while the density and compressible velocity modes decay algebraically like solutions to the heat equation. Subsequently, Tan and Wu \cite{TanWu2012} and Tan and Wang \cite{TanWang2013} developed negative Sobolev and Besov energy methods to derive optimal decay rates in $\mathbb{R}^3$ without requiring $L^1$ smallness on the initial data. When the far-field states at longitudinal infinity are distinct, Wang and Yang \cite{WangYang2007} proved the existence and nonlinear stability of planar diffusion waves for the two-dimensional damped Euler equations. Liao, Wang, and Yang \cite{LiaoWangYang2009} used a one-dimensional Euler solution as the comparison wave and obtained separate $L^p$ decay rates for the density, velocity, and their derivatives in two and three dimensions, under localization assumptions on the perturbation and its longitudinal primitive together with a transverse mass-balancing phase condition. For related studies on half-space problems and periodic perturbations, see \cite{DengWang2017} and \cite{GengMeiXiao2026}, respectively.

In recent years, considerable attention has been devoted to compressible Euler equations with variable damping coefficients. For time-dependent damping, asymptotic convergence to time-rescaled diffusion waves or critical wave profiles and optimal decay rates in multi-dimensions were proved in \cite{CuiYinZhangZhu2018,GengLinMei2020,LiLiMeiZhang2020,JiMei2023b}. For space-dependent or spatiotemporal damping, recent works have addressed initial-boundary value problems on the half-line \cite{RuZhang2024}, planar stationary solutions on the half-space \cite{RuanWang2026}, and spatiotemporal power-law coefficients in one dimension \cite{CaiLiuMeiWang2025,CaiLiuMeiWang2026,CaiLiuMeiWangCritical2026,Zhang2026}.

Closer to our present setting is the work of Matsumura and Nishihara \cite{MatsumuraNishihara2024}, who investigated the one-dimensional $p$-system with a space-dependent damping coefficient prescribed in Lagrangian mass coordinates and proved convergence to nonlinear diffusion waves without requiring the spatial variation of the damping to be small. However, there is a fundamental structural distinction between Lagrangian and Eulerian space-dependent damping when the far-field densities are distinct. In Lagrangian coordinates, the damping coefficient is attached to material particles and remains stationary in the computational frame. In the Eulerian system \eqref{Euler}, by contrast, the inhomogeneous medium is fixed in physical space while the fluid particles move across the variable-damping region; transforming \eqref{Euler} to Lagrangian coordinates turns the damping coefficient into a solution-dependent function along particle trajectories. Furthermore, in three space dimensions, any planar error term that is not identically zero fails to be square-integrable over the transverse plane. In this paper, we address the three-dimensional system \eqref{Euler} in the physical Eulerian frame with a space-dependent damping coefficient $a(x_1)$ whose deviation from a positive constant is compactly supported, without imposing any smallness condition on the spatial variation of $a(x_1)$ or its derivatives. Our main objectives are to construct an exact planar Euler wave connecting distinct far-field states $\rho_-\neq\rho_+$, establish its global nonlinear stability under small three-dimensional perturbations in $H^s(\mathbb{R}^3)$ ($s\ge 4$), and derive quantitative algebraic decay rates under the sole additional assumption that the initial density perturbation belongs to the negative Sobolev space $\dot{H}^{-1}(\mathbb{R}^3)$.

\subsection{Construction of the planar Euler wave and main results}\label{subsec:intro-results}

We first state the structural assumptions on the damping coefficient and the pressure. Let $s\ge4$ and $N\ge2s+8$ be integers, set $J=s+2$, and write $y=x_1$ for the longitudinal coordinate in one-dimensional profiles. The condition $N\ge2s+8$ covers the $J+2$ time derivatives of the phase in \eqref{phase} and the derivatives of $R^0$ up to parabolic order $2J+4$. We assume that $a(y)$ satisfies
\begin{equation}\label{assumptions1}
a-a_\infty\in C_c^{N+4}(\mathbb{R}),
\qquad a_\infty>0,
\qquad 0<a_0\le a(y)\le a_1<\infty\quad\text{for all }y\in\mathbb{R},
\end{equation}
where $a_\infty$ is the far-field damping constant and $a_0,a_1$ are uniform positive bounds. We emphasize that \emph{\textbf{no smallness condition}} is imposed on $a-a_\infty$ or its derivatives. Let $I\subset(0,\infty)$ be an open density interval and $I_0$ a bounded set of admissible far-field densities with $\overline{I_0}\subset I$. Fix a compact interval $K\subset I$ with $\overline{I_0}\subset\operatorname{int}K$. We assume that the pressure $p$ satisfies
\begin{equation}\label{assumptions2}
p\in C^{N+6}(I),
\qquad p'(r)>0\quad\text{for all }r\in I.
\end{equation}
By continuity and strict hyperbolicity on $K$, we have
\begin{equation*}
c_p:=\min_{r\in K}p'(r)>0,
\qquad
C_p:=\max_{r\in K}p'(r)<\infty.
\end{equation*}
For any pair of far-field states $\rho_{\pm}\in I_0$, we denote the wave strength and shifted time by
\begin{equation*}
\varrho=\rho_+-\rho_-,
\qquad \delta=|\varrho|,
\qquad T=1+t.
\end{equation*}

To analyze three-dimensional perturbations in $H^s(\mathbb{R}^3)$, one cannot perturb directly around an approximate one-dimensional diffusion wave, because its momentum residual depends only on the longitudinal coordinate and is not square-integrable over the transverse variables. Instead, we construct \emph{\textbf{an exact planar solution}} of \eqref{Euler} in four steps:

\medskip\noindent
\textbf{Step 1: Harmonic coordinate and deformed diffusion profile.}
Let $\Theta(\xi)$ be the self-similar diffusion profile connecting $\rho_-$ and $\rho_+$ for the constant far-field damping $a_\infty$, defined by
\begin{equation}\label{similarity}
R^0(t,z)=\Theta\!\left(\frac{z}{\sqrt T}\right),
\qquad
a_\infty R^0_t=\partial_z^2p(R^0),
\qquad
\Theta(\pm\infty)=\rho_\pm.
\end{equation}
To balance the variable damping coefficient in Darcy's law, we introduce the harmonic coordinate $z(y)$ associated with the variable-coefficient medium:
\begin{equation}\label{harmonic}
z(y)=\int_0^y\frac{a(\eta)}{a_\infty}\,d\eta,\qquad
z'(y)=\frac{a(y)}{a_\infty},\qquad B=\sup_{y\in\mathbb{R}}|z(y)-y|<\infty,
\end{equation}
where $B$ is finite because $a-a_\infty$ has compact support.

\medskip\noindent
\textbf{Step 2: Mass-balancing phase shift.}
Because the Jacobian $z'(y)$ in \eqref{harmonic} is generally nonconstant, the composite profile $R^0(t,z(y))$ does not automatically preserve its relative mass with respect to $R^0(t,y)$. We therefore adjust the profile so that its relative mass remains equal to its initial value. When $\delta=0$, the profile reduces to the constant state $\rho_-$ with zero phase shift. When $\delta>0$, we introduce the relative mass functional
\[
\mathcal M(t,\eta)
=\int_{\mathbb{R}}
\bigl(R^0(t,z(y)-\eta)-R^0(t,y)\bigr)\,dy
\]
and determine a time-dependent phase shift $\chi(t)$ via the implicit mass-conservation condition
\begin{equation}\label{phase}
\mathcal M(t,\chi(t))=\mathcal M(0,0).
\end{equation}
We then define the phase-shifted approximate density $R$ and Darcy momentum flux $M^0$ by
\begin{equation}\label{approximate}
R(t,y)=R^0(t,z(y)-\chi(t)),\qquad
M^0(t,y)=-\frac{1}{a_\infty}p(R^0)_z(t,z(y)-\chi(t)).
\end{equation}
By \eqref{similarity}--\eqref{approximate}, the pair $(R,M^0)$ satisfies the inhomogeneous Darcy law identically, while its continuity defect takes the localized form
\begin{equation}\label{Darcy}
p(R)_y+aM^0=0,\qquad
R_t+(M^0)_y
=(1-z'(y))R^0_t\bigl(t,z(y)-\chi(t)\bigr)
-\chi'(t)R^0_z\bigl(t,z(y)-\chi(t)\bigr).
\end{equation}

\medskip\noindent
\textbf{Step 3: Continuity correction and momentum residual.}
Differentiating the mass-balance relation \eqref{phase} in time ensures that the continuity defect in \eqref{Darcy} has zero total integral over $\mathbb{R}$ for every $t\ge 0$:
\[
\int_{\mathbb{R}}\bigl(R_t+(M^0)_y\bigr)\,dy=0.
\]
This allows us to define a spatial anti-derivative correction $n(t,y)$ and the corrected momentum $M(t,y)$ by
\begin{equation}\label{continuity-correction}
n(t,y)=-\int_{-\infty}^y
\bigl(R_t+(M^0)_y\bigr)(t,\eta)\,d\eta,
\qquad M=M^0+n,
\end{equation}
which satisfy the exact continuity equation and vanish at spatial infinity:
\begin{equation}\label{exact-continuity}
R_t+M_y=0,\qquad n(t,\pm\infty)=0.
\end{equation}
By \eqref{Darcy}, the resulting momentum residual of the corrected pair $(R,M)$ is given by
\begin{equation}\label{residual}
F:=M_t+\partial_y\left(\frac{M^2}{R}+p(R)\right)+aM
=M_t+\left(\frac{M^2}{R}\right)_y+an.
\end{equation}

\medskip\noindent
\textbf{Step 4: Exact wave reconstruction via a scalar damped hyperbolic problem.}
We seek an exact solution $(\bar\rho,\bar m)$ to the one-dimensional damped Euler system
\begin{equation}\label{Euler1d}
\bar\rho_t+\bar m_y=0,
\qquad
\bar m_t+\partial_y\left(
\frac{\bar m^2}{\bar\rho}+p(\bar\rho)
\right)
=-a(y)\bar m,
\end{equation}
with the deformed-diffusion initial data
\begin{equation}\label{natural-data}
\bar\rho(0,y)=R^0(0,z(y)),
\qquad
\bar m(0,y)
=-\frac{1}{a_\infty}
\left.\partial_zp(R^0(0,z))\right|_{z=z(y)}.
\end{equation}
Introducing the integrated density perturbation $\phi(t,y)$, we express $(\bar\rho,\bar m)$ as
\begin{equation}\label{reconstruction}
\phi(t,y)=\int_{-\infty}^y(\bar\rho-R)(t,\eta)\,d\eta,
\qquad
\bar\rho=R+\phi_y,
\qquad
\bar m=M-\phi_t.
\end{equation}
Subtracting the approximate equations \eqref{exact-continuity}--\eqref{residual} from \eqref{Euler1d} reduces the construction of $(\bar\rho,\bar m)$ to the scalar quasilinear damped wave equation
\begin{equation}\label{scalar}
\left\{
\begin{aligned}
&\phi_{tt}
-\partial_y\Phi(R,M,\phi_y,\phi_t)
+a\phi_t=F,\\
&\phi(0,y)=0,
\qquad \phi_t(0,y)=n(0,y),
\end{aligned}
\right.
\end{equation}
where the nonlinear flux difference is defined by
\begin{equation}\label{flux}
\Phi(R,M,\phi_y,\phi_t)
=\frac{(M-\phi_t)^2}{R+\phi_y}+p(R+\phi_y)
-\frac{M^2}{R}-p(R).
\end{equation}
Any global classical solution $\phi$ of \eqref{scalar} with $R+\phi_y\in K$ yields, via \eqref{reconstruction}, an exact classical solution $(\bar\rho,\bar m)$ of \eqref{Euler1d}--\eqref{natural-data}.

\medskip
Setting $\bar u=\bar m/\bar\rho$ and $e_1=(1,0,0)$, the planar extension of $(\bar\rho,\bar u e_1)$ to $\mathbb{R}^3$ is an exact solution to the three-dimensional Euler system \eqref{Euler}. Decomposing a general three-dimensional solution $(\rho,u)$ of \eqref{Euler} as
\begin{equation}\label{3d-perturbation}
\varphi(t,x)=\rho(t,x)-\bar\rho(t,x_1),
\qquad
\psi(t,x)=u(t,x)-\bar u(t,x_1)e_1,
\end{equation}
and subtracting the planar background equations from \eqref{Euler}, we obtain the homogeneous three-dimensional perturbation system
\begin{equation}\label{3d-equations}
\left\{\begin{aligned}
&\varphi_t+u\cdot\nabla\varphi+\rho\operatorname{div}\psi
+\psi_1\bar\rho_{x_1}+\varphi\bar u_{x_1}=0,\\
&\psi_t+u\cdot\nabla\psi+\frac{p'(\rho)}{\rho}\nabla\varphi
+a\psi+\psi_1\bar u_{x_1}e_1
+\left(\frac{p'(\rho)}{\rho}
-\frac{p'(\bar\rho)}{\bar\rho}\right)
\bar\rho_{x_1}e_1=0,\\
&(\varphi,\psi)(0,x)=(\varphi_0,\psi_0)(x)
:=\bigl(\rho_0(x)-\bar\rho(0,x_1),\,u_0(x)-\bar u(0,x_1)e_1\bigr).
\end{aligned}\right.
\end{equation}
With $I_0$ fixed, we choose the constants
\[
\delta_0=\delta_0(a,p,K,s)>0,\qquad
\varepsilon_0=\varepsilon_0(a,p,K,s)>0
\]
sufficiently small so that all smallness requirements in Theorems~\ref{wave-theorem}, \ref{stability}, and \ref{decay-theorem} are satisfied. These constants are independent of $\|\varphi_0\|_{\dot H^{-1}}$. Throughout the paper, $C=C(a,p,K,s)$ denotes a positive constant that may vary from line to line. Set
\begin{equation*}
d_K:=\operatorname{dist}(\overline{I_0},\partial K)>0.
\end{equation*}
Taking $\delta_0$ and $\varepsilon_0$ sufficiently small ensures that
\[
\|\phi_y(t)\|_{L^\infty(\mathbb{R})}\le \frac{d_K}{4},
\qquad
\|\varphi(t)\|_{L^\infty(\mathbb{R}^3)}\le \frac{d_K}{4},
\]
so that $\bar\rho=R+\phi_y$ and $\rho=\bar\rho+\varphi$ remain in the interior of $K$ for all $t\ge 0$.

Our main results are stated in the following three theorems and corollary.

\begin{theorem}[Exact planar Euler wave]\label{wave-theorem}
Assume that \eqref{assumptions1} and \eqref{assumptions2} hold. There exists a constant $\delta_0>0$ such that for any $\rho_\pm\in I_0$ with $\delta\le\delta_0$, the one-dimensional Cauchy problem \eqref{Euler1d}--\eqref{natural-data} admits a unique global classical solution $(\bar\rho,\bar m)$ satisfying
\[
\bar\rho(t,y)\in K,
\qquad
\lim_{y\to\pm\infty}
(\bar\rho,\bar m)(t,y)
=(\rho_\pm,0),
\qquad t\ge 0,
\]
whose planar extension solves \eqref{Euler}. Moreover, there exist a finite asymptotic phase shift $\chi_\infty$ and a nonnegative remainder $r(t)$, defined in \eqref{constructed-remainder-definition}, such that
\begin{equation}\label{r-bound}
\|r\|_{L^1(0,\infty)}
+\|r\|_{L^\infty(0,\infty)}
\le C_a\delta,
\end{equation}
and for all $t\ge0$, $y\in\mathbb{R}$, and integers $1\le k\le s+1$,
\begin{equation}\label{exact-wave-bounds}
\begin{aligned}
|\partial_y^k\bar\rho(t,y)|+|\bar u(t,y)|
&\le C_a\delta T^{-\frac12}e^{-c\frac{y^2}{T}}+r(t),\\
|\partial_y^k\bar u(t,y)|
&\le C_a\delta T^{-1}e^{-2c\frac{y^2}{T}}+r(t).
\end{aligned}
\end{equation}
Furthermore, the planar density converges uniformly toward the shifted diffusion profile in the harmonic coordinate at the rate
\begin{equation}\label{wave-asymptotic}
\|\bar\rho(t,\cdot)
-R^0(t,z(\cdot)-\chi_\infty)\|_{L^\infty(\mathbb{R})}
\le C_a\delta T^{-\frac34}.
\end{equation}
When $\delta=0$, the solution reduces to the constant equilibrium state $(\rho_-,0)$ with $r\equiv 0$ and $\chi_\infty=0$.
\end{theorem}

\begin{theorem}[Global nonlinear stability and strong convergence]\label{stability}
Assume that \eqref{assumptions1} and \eqref{assumptions2} hold, and let $(\bar\rho,\bar m)$ be the exact planar Euler wave constructed in Theorem~\ref{wave-theorem}. If $0\le\delta\le\delta_0$ and $\|\varphi_0,\psi_0\|_{H^s}\le\varepsilon_0$, then the Cauchy problem \eqref{Euler} admits a unique global classical solution $(\rho,u)$ such that the perturbation $(\varphi,\psi)$ defined by \eqref{3d-perturbation} satisfies
\[
(\varphi,\psi)\in
C([0,\infty);H^s(\mathbb{R}^3))
\cap C^1([0,\infty);H^{s-1}(\mathbb{R}^3))
\]
and obeys the uniform energy and dissipation estimate
\begin{equation}\label{3d-energy}
\sup_{t\ge0}\|\varphi(t),\psi(t)\|_{H^s}^2
+\int_0^\infty
\left(
\|\psi(t)\|_{H^s}^2
+\|\nabla\varphi(t)\|_{H^{s-1}}^2
+\left\|
T^{-\frac12}e^{-c\frac{x_1^2}{T}}\varphi(t)
\right\|_2^2
\right)dt
\le C_a\|\varphi_0,\psi_0\|_{H^s}^2.
\end{equation}
Moreover, as $t\to\infty$, the perturbation vanishes strongly:
\begin{equation}\label{3d-convergence}
\lim_{t\to\infty}\|\varphi(t),\psi(t)\|_{H^s(\mathbb{R}^3)}=0,
\qquad
\lim_{t\to\infty}\|\varphi(t),\psi(t)\|_{L^p(\mathbb{R}^3)}=0
\quad\text{for all }2\le p\le\infty.
\end{equation}
\end{theorem}

\begin{theorem}[Algebraic decay rates]\label{decay-theorem}
Under the assumptions of Theorem~\ref{stability}, suppose in addition that $\varphi_0$ belongs to the homogeneous negative Sobolev space $\dot{H}^{-1}(\mathbb{R}^3)$, defined as the dual of $\dot H^1(\mathbb{R}^3)$ with norm
\[
\|f\|_{\dot H^{-1}}
=\bigl\||\xi|^{-1}\widehat f(\xi)\bigr\|_{L^2(\mathbb{R}^3)}.
\]
Then the global perturbation $(\varphi,\psi)$ given by Theorem~\ref{stability} satisfies
\begin{equation}\label{decay-energy-bound}
\begin{aligned}
&\sup_{t\ge0}
\left\{
\|\varphi(t)\|_{\dot H^{-1}}^2
+T\|\varphi(t),\psi(t)\|_{H^s}^2
\right\}
+\int_0^\infty
\|\varphi(t),\psi(t)\|_{H^s}^2\,dt\\
&\quad+\int_0^\infty
T\left(
\|\psi(t)\|_{H^s}^2
+\|\nabla\varphi(t)\|_{H^{s-1}}^2
\right)dt
\le C_a\left(\|\varphi_0,\psi_0\|_{H^s}^2+\|\varphi_0\|_{\dot H^{-1}}^2\right).
\end{aligned}
\end{equation}
In particular, for all $t\ge 0$,
\begin{equation}\label{decay-rate}
\|\varphi(t),\psi(t)\|_{H^s}
\le C_a\left(\|\varphi_0,\psi_0\|_{H^s}^2+\|\varphi_0\|_{\dot H^{-1}}^2\right)^{\frac{1}{2}}T^{-\frac{1}{2}},
\end{equation}
and the improved asymptotic relation
\[
\lim_{t\to\infty}T^{\frac{1}{2}}\|\varphi(t),\psi(t)\|_{H^s}=0
\]
holds.
\end{theorem}

Combining \eqref{wave-asymptotic} with Theorems~\ref{stability} and~\ref{decay-theorem} yields the following corollary concerning the asymptotic convergence toward the Darcy diffusion profile.

\begin{corollary}[Uniform convergence to the Darcy diffusion profile]\label{cor:diffusion-uniform}
Let $(\rho,u)$ be the global classical solution to \eqref{Euler} obtained in Theorem~\ref{stability}.
\begin{enumerate}
\renewcommand{\labelenumi}{\textup{(\roman{enumi})}}
\item Under the assumptions of Theorem~\ref{stability}, the three-dimensional density converges uniformly to the shifted diffusion profile in the harmonic coordinate:
\begin{equation*}
\lim_{t\to\infty}\|\rho(t,\cdot)
-R^0(t,z(x_1)-\chi_\infty)\|_{L^\infty(\mathbb{R}^3)}
=0.
\end{equation*}
\item Under the assumptions of Theorem~\ref{decay-theorem}, there holds
\begin{equation*}
\|\rho(t,\cdot)-R^0(t,z(x_1)-\chi_\infty)\|_{L^\infty(\mathbb{R}^3)}
\le C_a\left(\|\varphi_0,\psi_0\|_{H^s}^2+\|\varphi_0\|_{\dot H^{-1}}^2\right)^{\frac{1}{2}}T^{-\frac{1}{2}}
+C_a\delta T^{-\frac{3}{4}},
\end{equation*}
and moreover,
\[
\lim_{t\to\infty}T^{\frac{1}{2}}\|\rho(t,\cdot)-R^0(t,z(x_1)-\chi_\infty)\|_{L^\infty(\mathbb{R}^3)}=0.
\]
\item Under the assumptions of Theorem~\ref{decay-theorem},
\begin{equation}\label{local-profile-expansion}
T^{\frac12}\bigl(\rho(t,x)-\Theta(0)\bigr)
\longrightarrow
\Theta'(0)\bigl(z(x_1)-\chi_\infty\bigr)
\qquad (t\to\infty),
\end{equation}
uniformly for $|x_1|\le L$ and $x'\in\mathbb{R}^2$, for every $L>0$. The same limit holds for $\bar\rho(t,x_1)$ under the assumptions of Theorem~\ref{wave-theorem}.
\end{enumerate}
\end{corollary}

\subsection{Strategy of the proof}\label{subsec:intro-ideas}

The main objective of this paper is to analyze the three-dimensional compressible Euler equations \eqref{Euler} in the presence of large spatial variations in the Eulerian damping coefficient $a(x_1)$, connecting distinct far-field states $\rho_-\neq\rho_+$. The proof is organized around three main steps: the construction of an exact planar background wave, the uniform energy estimates for the three-dimensional perturbation, and the derivation of algebraic decay rates via an adapted elliptic potential. Below we explain the underlying analytical mechanisms and the main ideas behind each step.

\subsubsection*{Construction of the exact planar background wave}
In constant-damping problems or in one space dimension, asymptotic stability can often be proved by directly perturbing around an approximate diffusion profile. In three space dimensions, however, this direct approach encounters a fundamental geometric obstacle: any approximate one-dimensional profile leaves a nonzero momentum residual that depends only on the longitudinal coordinate $x_1$ and is independent of the transverse variables $x'=(x_2,x_3)$. Consequently, such a residual is not square-integrable over $\mathbb{R}^3$, preventing any direct three-dimensional energy estimate.

To circumvent this difficulty, we reconstruct an \emph{exact} planar solution $(\bar\rho,\bar m)$ to \eqref{Euler1d}. This construction proceeds in four stages:
First, to absorb the space-dependent damping coefficient into the spatial metric, we introduce the harmonic coordinate $z(y)=\int_0^y a(\eta)/a_\infty\,d\eta$. In this coordinate, the self-similar diffusion profile $R^0(t,z)$ satisfies the inhomogeneous Darcy law identically.
Second, because the transformation Jacobian $z'(y)=a(y)/a_\infty$ is nonconstant, the composite profile $R^0(t,z(y))$ does not automatically preserve the total mass relative to $R^0(t,y)$. We restore exact mass conservation by introducing a time-dependent phase shift $\chi(t)$ governed by the implicit relation $\mathcal{M}(t,\chi(t))=\mathcal{M}(0,0)$. Since $a(y)-a_\infty$ is compactly supported and the self-similar profile $\partial_t R^0$ gains an extra decay factor on bounded domains, the continuity defect gains an additional $T^{-1/2}$ decay factor, rendering both $\chi'(t)$ and the momentum residual time-integrable.
Third, because the continuity defect has zero total integral, we define an antiderivative correction $n(t,y)$ to obtain an exact conservation of mass for the corrected pair $(R,M)$.
Fourth, we seek the exact wave as $(\bar\rho,\bar m)=(R+\phi_y, M-\phi_t)$, reducing the problem to a scalar quasilinear damped wave equation \eqref{scalar} for the integrated correction $\phi$. By establishing a hierarchy of time-weighted energy estimates and spatial recovery estimates for \eqref{scalar}, we obtain global existence for $\phi$ and prove that the remainder $r(t)$ in \eqref{exact-wave-bounds} belongs to $L^1(0,\infty)$, ensuring that the planar wave converges to the deformed diffusion profile at the algebraic rate $T^{-3/4}$.

\subsubsection*{Global stability and strong convergence in $H^s(\mathbb{R}^3)$}
With the exact planar background $(\bar\rho,\bar u e_1)$ established, we analyze the three-dimensional perturbation system \eqref{3d-equations}. When taking spatial derivatives of the variable damping term $-a(x_1)\psi$, the derivatives of $a(x_1)$ generate commutator terms of lower order. Since no smallness condition is imposed on the variation of $a(x_1)$, its gradients may be arbitrarily large, so these commutators cannot be absorbed at the same derivative level.
To resolve this issue, we exploit the strictly lower-triangular structure of the damping commutators by designing a weighted energy functional
\[
E_s(t)=\sum_{k=0}^s c_k S_k(t)+\kappa\mathcal{K}(t),
\]
where the positive coefficients are chosen sequentially in descending order $c_s, c_{s-1}, \dots, c_0$ with $c_k \ll c_{k-1}$. In this way, the damping dissipation generated at order $k-1$ dominates the commutator errors produced at order $k$.

In addition, the zero-order density perturbation $\varphi$ experiences no direct frictional damping and couples with the gradients of the background wave. We test the conservative continuity equation with a Gaussian-integrated spatial multiplier to extract a coercive Gaussian-weighted density dissipation term. This term controls the background interaction errors and enables the closure of the uniform energy estimate \eqref{3d-energy}. Combining this with a low-frequency analysis of the continuity equation yields the strong convergence of $(\varphi,\psi)$ in $H^s(\mathbb{R}^3)$ as $t\to\infty$ without requiring any $L^1$ or negative Sobolev assumption on the initial data.

\subsubsection*{Adapted elliptic potential method for algebraic decay}
Under the additional assumption that $\varphi_0\in\dot{H}^{-1}(\mathbb{R}^3)$, we establish the quantitative algebraic decay rate $(1+t)^{-1/2}$ in $H^s(\mathbb{R}^3)$. For constant damping, this rate is traditionally obtained by applying the fractional operator $(-\Delta)^{-1/2}$ to the system. In the present setting, however, $(-\Delta)^{-1/2}$ fails to commute with multiplication by the variable coefficient $a(x_1)$, creating nonlocal commutators that are difficult to control.

To overcome this structural barrier, we introduce a variable-coefficient divergence-form elliptic operator adapted to the medium:
\[
\mathcal{A}=-\operatorname{div}\bigl(a(x_1)^{-1}\nabla\bigr),
\]
and associate to the density perturbation its elliptic potential $\zeta=\mathcal{A}^{-1}\varphi\in\dot{H}^1(\mathbb{R}^3)$. Testing the momentum equation with the weighted gradient $a(x_1)^{-1}\nabla\zeta$ cancels the variable coefficient in the damping term, transforming it into the time derivative of the equivalent negative-Sobolev energy $\int_{\mathbb{R}^3}a^{-1}|\nabla\zeta|^2\,dx$. Concurrently, integration by parts on the pressure gradient yields coercive $L^2$ dissipation for the density perturbation $\varphi$. Combining this with anisotropic elliptic estimates derived via transverse difference quotients, we close the coupled energy-dissipation inequality and establish the $(1+t)^{-1/2}$ decay rate.

\subsection{Notation and outline of the paper}\label{subsec:intro-notation}

Throughout the paper, for functions of a single spatial variable $y\in\mathbb{R}$, we abbreviate
\[
\begin{gathered}
\|f\|_{H^k}=\|f\|_{H^k(\mathbb{R})},\qquad
\|f\|_2=\|f\|_{L^2(\mathbb{R})},\qquad
\|f\|_\infty=\|f\|_{L^\infty(\mathbb{R})},\\
(f,g)=\int_{\mathbb{R}}f(y)g(y)\,dy,\qquad
\|(f,g)\|_{H^k}=\bigl(\|f\|_{H^k}^2+\|g\|_{H^k}^2\bigr)^{\frac{1}{2}}.
\end{gathered}
\]
In Sections~\ref{sec:stability} and~\ref{sec:decay}, where three-dimensional perturbations are studied, all unspecified Lebesgue and Sobolev norms are taken over $\mathbb{R}^3$. Generic positive constants independent of $t$ and $\delta$ are denoted by $C$ or $c$; when we wish to emphasize dependence on the fixed medium parameters, we write $C_a$ or $c_a$. The Gaussian exponent $c>0$ is chosen sufficiently small in terms of the background parameters and kept fixed throughout Sections~\ref{sec:stability} and~\ref{sec:decay}.

The remainder of the paper is organized as follows. In Section~\ref{sec:approximate}, we construct the planar Euler wave and prove Theorem~\ref{wave-theorem}. Section~\ref{sec:stability} establishes the global $H^s(\mathbb{R}^3)$ stability and strong asymptotic convergence, proving Theorem~\ref{stability} and Corollary~\ref{cor:diffusion-uniform}(i). Finally, Section~\ref{sec:decay} is devoted to the elliptic estimates and algebraic decay rates in Theorem~\ref{decay-theorem} and Corollary~\ref{cor:diffusion-uniform}(ii)--(iii).

\section{Construction of the planar Euler wave}\label{sec:approximate}

This section is devoted to the construction of the exact planar Euler wave and the proof of Theorem~\ref{wave-theorem}.

\subsection{The approximate wave}\label{subsec:approximate-wave}

We first construct the self-similar diffusion profile $\Theta$ in \eqref{similarity} and record its pointwise Gaussian decay rates. Consider the closed, bounded subset of $C_b(\mathbb{R})$ given by
\[
\mathcal X=
\left\{
w\in C_b({\mathbb{R}}):
\min\{\rho_-,\rho_+\}\le w(\xi)\le\max\{\rho_-,\rho_+\}
\text{ for all }\xi\in{\mathbb{R}}
\right\},
\]
which is a complete metric space under the supremum norm. Recall the compact interval $K\subset I$ fixed in Section~\ref{sec:main}. Every $w\in\mathcal X$ takes values in $K$, on which \eqref{assumptions1} and \eqref{assumptions2} ensure the uniform bounds
\begin{equation}\label{diffusion-pressure-bounds}
0<c_p\le p'(r)\le C_p,\qquad
\max_{0\le \ell\le N-1}
\left\|\left(\frac{1}{p'}\right)^{(\ell)}\right\|_{L^\infty(K)}
\le C,
\qquad r\in K.
\end{equation}
For each $w\in\mathcal X$, we define the nonlinear integral operator $\mathcal{T}$ on $\mathcal{X}$ by
\begin{equation}\label{contraction}
K_w(\xi)
=\frac{1}{p'(w(\xi))}
\exp\left(
-\frac{a_\infty}{2}
\int_0^\xi\frac{\eta}{p'(w(\eta))}\,d\eta
\right),\qquad
(\mathcal T w)(\xi)
=\rho_-+\varrho
\frac{\int_{-\infty}^{\xi}K_w(\eta)\,d\eta}
{\int_{{\mathbb{R}}}K_w(\eta)\,d\eta}.
\end{equation}
From the uniform bounds in \eqref{diffusion-pressure-bounds}, we immediately obtain the Gaussian kernel estimates
\begin{equation}\label{diffusion-kernel-bounds}
ce^{-C\xi^2}\le K_w(\xi)\le Ce^{-c\xi^2},
\qquad
c\le\int_{\mathbb{R}}K_w(\eta)\,d\eta\le C,
\end{equation}
and, for any pair $w_1,w_2\in\mathcal X$, the Lipschitz bounds
\begin{equation}\label{diffusion-contraction-bound}
|K_{w_1}(\xi)-K_{w_2}(\xi)|
\le C(1+\xi^2)e^{-c\xi^2}\|w_1-w_2\|_\infty,\qquad
\|\mathcal T w_1-\mathcal T w_2\|_\infty
\le C\delta\|w_1-w_2\|_\infty.
\end{equation}

\begin{lemma}\label{lem:self-similar-diffusion}
Assume that \eqref{assumptions1} and \eqref{assumptions2} hold. For $\delta>0$ sufficiently small, there exists a unique self-similar profile $\Theta\in C^N(\mathbb{R})$ satisfying \eqref{similarity}. Moreover, there exist constants $C,c>0$, independent of $t,z$, and $\delta$, such that for all $t\ge0$, $z\in{\mathbb{R}}$, and nonnegative integers $j,k$ with $1\le2j+k\le N$,
\begin{equation}\label{similarity-bounds}
|\partial_t^j\partial_z^kR^0(t,z)|
\le C\delta T^{-j-\frac{k}{2}}e^{-c\frac{z^2}{T}}.
\end{equation}
In addition, for every $L>0$, there exists $C_L>0$ such that for all $t\ge0$, $|z|\le L$, and nonnegative integers $j,k$ with $j\ge1$ and $2j+k\le N$,
\begin{equation}\label{localized}
|\partial_t^j\partial_z^kR^0(t,z)|
\le C_L\delta T^{-j-\frac{1}{2}}.
\end{equation}
Finally, for all $t\ge0$,
\begin{equation}\label{diffusion-total-jump}
\int_{{\mathbb{R}}}R^0_z(t,z)\,dz=\varrho.
\end{equation}
\end{lemma}

\begin{proof}
By \eqref{contraction} and \eqref{diffusion-kernel-bounds}, $\mathcal T$ maps $\mathcal X$ into itself. Choosing $\delta>0$ small enough so that $C\delta<1$ in \eqref{diffusion-contraction-bound}, the contraction mapping principle yields a unique fixed point $\Theta\in\mathcal X$. Differentiating \eqref{contraction} shows that $\Theta$ is continuously differentiable with derivative
\begin{equation}\label{diffusion-profile-derivative}
\Theta'(\xi)
=\frac{\varrho K_\Theta(\xi)}
{\int_{{\mathbb{R}}}K_\Theta(\eta)\,d\eta}.
\end{equation}
Bootstrapping regularity from \eqref{diffusion-pressure-bounds}, \eqref{contraction}, and \eqref{diffusion-profile-derivative} gives $\Theta\in C^N({\mathbb{R}})$. Furthermore, differentiating $p'(\Theta)K_\Theta$ in \eqref{contraction}, it follows from \eqref{diffusion-profile-derivative} that $\Theta$ satisfies the self-similar differential equation
\begin{equation}\label{diffusion-profile-equation}
\bigl(p'(\Theta)\Theta'\bigr)'
+\frac{a_\infty}{2}\xi\Theta'=0,
\end{equation}
together with the boundary conditions at $\pm\infty$ ensured by \eqref{contraction} and \eqref{diffusion-kernel-bounds}. Defining $R^0(t,z)$ as in \eqref{similarity}, we compute from \eqref{diffusion-profile-equation} that
\[
\begin{aligned}
R^0_t(t,z)
&=-\frac{z}{2T^{\frac{3}{2}}}
\Theta'\!\left(\frac{z}{\sqrt T}\right),\\
\partial_z^2p(R^0(t,z))
&=\frac{1}{T}
\bigl(p'(\Theta)\Theta'\bigr)'\Big|_{\xi=\frac{z}{\sqrt T}}
=-\frac{a_\infty z}{2T^{\frac{3}{2}}}
\Theta'\!\left(\frac{z}{\sqrt T}\right)
=a_\infty R^0_t(t,z),
\end{aligned}
\]
which verifies \eqref{similarity}.

To establish the derivative estimates, we fix $c=a_\infty/(8C_p)$. Then \eqref{diffusion-pressure-bounds} and \eqref{contraction} imply
\[
K_\Theta(\xi)\le c_p^{-1}e^{-2c\xi^2},
\]
which combined with \eqref{diffusion-kernel-bounds} and \eqref{diffusion-profile-derivative} gives
\begin{equation}\label{diffusion-first-order-bound}
|\Theta'(\xi)|+|p'(\Theta(\xi))\Theta'(\xi)|
\le C\delta e^{-2c\xi^2}.
\end{equation}
Rewriting \eqref{diffusion-profile-equation} as
\[
\Theta''
=-\frac{p''(\Theta)}{p'(\Theta)}(\Theta')^2
-\frac{a_\infty\xi}{2p'(\Theta)}\Theta',
\]
we deduce from \eqref{diffusion-first-order-bound} and $\delta\le1$ that
\begin{equation*}\label{diffusion-second-order-bound}
|\Theta''(\xi)|
+\left|\bigl(p'(\Theta)\Theta'\bigr)'(\xi)\right|
\le C\delta^2e^{-4c\xi^2}
+C\delta|\xi|e^{-2c\xi^2}\le C\delta(1+|\xi|)e^{-2c\xi^2}.
\end{equation*}
Proceeding by induction on the derivative order, suppose that for some integer $3\le m\le N$ and all $1\le r<m$,
\[
|\Theta^{(r)}(\xi)|
+\left|
\partial_\xi^{r-1}\bigl(p'(\Theta)\Theta'\bigr)(\xi)
\right|
\le C\delta(1+|\xi|)^{r-1}e^{-2c\xi^2}.
\]
Differentiating \eqref{diffusion-profile-equation} $m-2$ times yields
\[
\partial_\xi^{m-1}\bigl(p'(\Theta)\Theta'\bigr)
=-\frac{a_\infty}{2}
\left(\xi\Theta^{(m-1)}+(m-2)\Theta^{(m-2)}\right),
\]
and hence, by the induction hypothesis,
\[
\left|
\partial_\xi^{m-1}\bigl(p'(\Theta)\Theta'\bigr)(\xi)
\right|
\le C\left(
|\xi|\,|\Theta^{(m-1)}(\xi)|
+|\Theta^{(m-2)}(\xi)|
\right)\le C\delta(1+|\xi|)^{m-1}e^{-2c\xi^2}.
\]
Writing
\[
\Theta'=\frac{1}{p'(\Theta)}\bigl(p'(\Theta)\Theta'\bigr)
\]
and applying Leibniz's rule together with \eqref{diffusion-pressure-bounds} and the induction hypothesis, we obtain
\[
|\Theta^{(m)}(\xi)|
\le C\sum_{\ell=0}^{m-1}
\left|
\partial_\xi^\ell\bigl(p'(\Theta)\Theta'\bigr)(\xi)
\right|\le C\delta(1+|\xi|)^{m-1}e^{-2c\xi^2}.
\]
By induction, it follows that for all $1\le m\le N$,
\begin{equation}\label{diffusion-profile-bounds}
|\Theta^{(m)}(\xi)|
+\left|
\partial_\xi^{m-1}\bigl(p'(\Theta)\Theta'\bigr)(\xi)
\right|
\le C\delta(1+|\xi|)^{m-1}e^{-2c\xi^2}.
\end{equation}

Now, for any nonnegative integers $j,k$ satisfying $1\le2j+k\le N$, repeated differentiation of $R^0(t,z)$ in \eqref{similarity} shows that
\begin{equation}\label{diffusion-mixed-expansion}
|\partial_t^j\partial_z^kR^0(t,z)|
\le C T^{-j-\frac{k}{2}}
\sum_{\substack{0\le\ell\le j\\k+\ell\ge1}}
\left|\frac{z}{\sqrt T}\right|^\ell
\left|
\Theta^{(k+\ell)}
\!\left(\frac{z}{\sqrt T}\right)
\right|.
\end{equation}
Inserting \eqref{diffusion-profile-bounds} into \eqref{diffusion-mixed-expansion} and absorbing the polynomial factor via
\[
(1+|\xi|)^{N-1}e^{-2c\xi^2}\le Ce^{-c\xi^2}
\]
yields \eqref{similarity-bounds}. Moreover, when $k\ge1$, \eqref{localized} follows directly from \eqref{similarity-bounds}; when $k=0$ and $j\ge1$, every term in \eqref{diffusion-mixed-expansion} has $\ell\ge 1$, so that for $|z|\le L$,
\[
|\partial_t^jR^0(t,z)|
\le C\delta T^{-j}
\left|\frac{z}{\sqrt T}\right|\le C_L\delta T^{-j-\frac{1}{2}},
\]
which proves \eqref{localized}. Finally, \eqref{diffusion-profile-derivative} and \eqref{diffusion-kernel-bounds} show that $R^0_z$ has the same strict sign as $\varrho$ when $\varrho\ne0$, and integrating $R^0_z$ over $\mathbb{R}$ gives \eqref{diffusion-total-jump}.
\end{proof}

Next, we establish the existence, uniqueness, and large-time behavior of the mass-balancing phase $\chi(t)$ defined by \eqref{phase}.

\begin{lemma}\label{lem:phase}
Assume that \eqref{assumptions1} and \eqref{assumptions2} hold, with $0<\delta\le\delta_0$ and the profile constructed in Lemma~\ref{lem:self-similar-diffusion}. Then the implicit relation \eqref{phase} uniquely determines a phase function $\chi\in C^{J+2}([0,\infty))$ satisfying
\begin{equation}\label{phase-bound}
\chi(0)=0,\qquad |\chi(t)|\le2B,
\qquad t\ge 0,
\end{equation}
whose first derivative is given by
\begin{equation}\label{phase-derivative}
\chi'(t)=
\frac{\displaystyle\int_{{\mathbb{R}}}
(1-z'(y))R^0_t(t,z(y)-\chi(t))\,dy}
{\displaystyle\int_{{\mathbb{R}}}
R^0_z(t,z(y)-\chi(t))\,dy}.
\end{equation}
Moreover, there exists a finite asymptotic limit $\chi_\infty$ such that for all $t\ge0$ and $1\le j\le J+2$,
\begin{equation}\label{phase-decay}
|\partial_t^j\chi(t)|\le C_aT^{-j-\frac{1}{2}},\qquad
|\chi(t)-\chi_\infty|\le C_aT^{-\frac{1}{2}},
\end{equation}
where $C_a>0$ is independent of $t$ and $\delta$.
\end{lemma}

\begin{proof}
By \eqref{harmonic}, the strict sign of $R^0_z$, and \eqref{diffusion-total-jump}, the $\eta$-derivative of the relative mass functional satisfies
\[
\frac{a_\infty}{a_1}
\le
-\frac{\partial_\eta\mathcal M(t,\eta)}{\varrho}
=
\frac{1}{\varrho}\int_{{\mathbb{R}}}
R^0_z(t,z(y)-\eta)\,dy
\le
\frac{a_\infty}{a_0}.
\]
Furthermore, since $|z(y)-y|\le B$ by \eqref{harmonic}, the monotonicity of $R^0(t,\cdot)$ and the translation identity
\[
\int_{\mathbb{R}}\bigl(R^0(t,y-\eta)-R^0(t,y)\bigr)\,dy=-\varrho\eta
\]
imply that
\[
\left|\frac{\mathcal M(t,\eta)}{\varrho}+\eta\right|
\le B.
\]
Evaluating at $(t,\eta)=(0,0)$ shows that $|\mathcal{M}(0,0)|\le B\delta$, so any solution of \eqref{phase} must satisfy $|\chi(t)|\le 2B$. By the strict monotonicity of the relative mass functional with respect to $\eta$ and the implicit function theorem, \eqref{phase} uniquely determines $\chi\in C^{J+2}([0,\infty))$ satisfying \eqref{phase-bound}.

Next, integrating the diffusion equation in \eqref{similarity} and using the Gaussian decay of $R^0_z$ from Lemma~\ref{lem:self-similar-diffusion} gives
\[
\int_{{\mathbb{R}}}R^0_t(t,z)\,dz
=\frac{1}{a_\infty}
\left[p'(R^0)R^0_z\right]_{-\infty}^{+\infty}
=0.
\]
Changing variables via $z=z(y)$ shows that
\[
\int_{\mathbb{R}}z'(y)R^0_t(t,z(y)-\chi(t))\,dy=0,
\]
and differentiating \eqref{phase} with respect to $t$ yields \eqref{phase-derivative}.

To estimate $\chi'(t)$, note that $1-z'(y)$ is compactly supported and $\chi(t)$ is uniformly bounded by \eqref{phase-bound}. Consequently, the spatial argument $z(y)-\chi(t)$ remains within a fixed bounded interval on the support of $1-z'$, allowing us to apply the localized bound \eqref{localized} to the numerator of \eqref{phase-derivative}. Together with the lower bound on the denominator, this gives
\[
|\chi'(t)|
\le
\frac{a_1}{a_\infty\delta}
\int_{{\mathbb{R}}}|1-z'(y)|
\,|R^0_t(t,z(y)-\chi(t))|\,dy\le C_aT^{-\frac{3}{2}}.
\]
For higher-order derivatives $2\le j\le J+2$, we argue by induction on $j$: assume that the first bound in \eqref{phase-decay} holds for all $1\le\ell<j$. When differentiating the numerator and denominator of \eqref{phase-derivative} $r$ times in $t$ ($1\le r<j$), the resulting mixed derivatives of $R^0$ have parabolic order at most $2r+2\le2j\le N$. Combining the chain rule with the induction hypothesis, \eqref{similarity-bounds}, and \eqref{localized}, we find
\[
\left|
\frac{d^r}{dt^r}
\int_{{\mathbb{R}}}(1-z'(y))
R^0_t(t,z(y)-\chi(t))\,dy
\right|
\le C_a\delta T^{-r-\frac{3}{2}},\qquad
\left|
\frac{d^r}{dt^r}
\int_{{\mathbb{R}}}
R^0_z(t,z(y)-\chi(t))\,dy
\right|
\le C_a\delta T^{-r}.
\]
Multiplying \eqref{phase-derivative} by its denominator and differentiating $j-1$ times via Leibniz's rule then yields
\[
|\partial_t^j\chi(t)|
\le C_a\left(
T^{-j-\frac{1}{2}}
+\sum_{\ell=1}^{j-1}
T^{-\ell}|\partial_t^{j-\ell}\chi(t)|
\right)\le C_aT^{-j-\frac{1}{2}},
\]
closing the induction. Finally, since $\chi'\in L^1(0,\infty)$ and $\chi(0)=0$, we have
\[
\lim_{t\to\infty}\chi(t)
=\int_0^\infty\chi'(\tau)\,d\tau
=:\chi_\infty\in\mathbb{R}.
\]
Integrating the decay bound for $\chi'$ over $[t,\infty)$ yields
\[
|\chi(t)-\chi_\infty|
\le\int_t^\infty|\chi'(\tau)|\,d\tau
\le C_a\int_t^\infty(1+\tau)^{-\frac32}\,d\tau
\le C_aT^{-\frac12}.
\]
Furthermore, we use the mass constraint \eqref{phase} to determine $\chi_\infty$ explicitly. Set
\[
\begin{aligned}
d_-&:=\lim_{y\to-\infty}(z(y)-y)
=-\frac{1}{a_\infty}\int_{-\infty}^0(a-a_\infty)\,dy,\qquad
d_+:=\lim_{y\to+\infty}(z(y)-y)
=\frac{1}{a_\infty}\int_0^\infty(a-a_\infty)\,dy.
\end{aligned}
\]
Integration by parts and the substitution $w=z(y)-\eta$ give
\begin{equation*}\label{phase-mass-representation}
\mathcal M(t,\eta)
=\int_{\mathbb{R}}[w-z^{-1}(w+\eta)]R_z^0(t,w)\,dw.
\end{equation*}
Using \eqref{phase}, the compact support of $a-a_\infty$,
and the bounds for $\chi$ and $R_z^0$, we obtain
\[
\left|
\mathcal M(0,0)+\varrho\chi(t)
-d_-[\Theta(0)-\rho_-]
-d_+[\rho_+-\Theta(0)]
\right|
\le C_a\delta T^{-\frac12}.
\]
Letting $t\to\infty$ and dividing by $\varrho\ne0$, we conclude that
\begin{equation*}\label{phase-limit-formula}
\chi_\infty
=\frac{
d_-[\Theta(0)-\rho_-]
+d_+[\rho_+-\Theta(0)]
-\mathcal M(0,0)}
{\varrho}=\int_0^\infty\chi'(\tau)\,d\tau.
\end{equation*}
This completes the proof of Lemma~\ref{lem:phase}.
\end{proof}

With the profile $\Theta$ and phase $\chi(t)$ constructed in Lemmas~\ref{lem:self-similar-diffusion} and~\ref{lem:phase}, the approximate wave $(R,M^0)$, the continuity correction $(n,M)$, and the momentum residual $F$ are well defined by \eqref{approximate}, \eqref{continuity-correction}, and \eqref{residual}. The next lemma provides the pointwise and Sobolev decay bounds required for the analysis of the scalar correction equation.

\begin{lemma}\label{background-bounds}
Assume that \eqref{assumptions1} and \eqref{assumptions2} hold, and let $(R,M^0)$, $(n,M)$, and $F$ be defined by \eqref{approximate}, \eqref{continuity-correction}, and \eqref{residual} for $\delta\ge0$ sufficiently small. There exist constants $C_a,c>0$, independent of $t,y$, and $\delta$, such that for all $t\ge0$ and $y\in{\mathbb{R}}$, the following estimates hold:
\begin{enumerate}
\renewcommand{\labelenumi}{\textup{(\roman{enumi})}}
\item For all integers $1\le j,k\le J+1$,
\begin{equation}\label{background-profile-estimates}
\begin{aligned}
|\partial_y^kR(t,y)|+|M^0(t,y)|
&\le C_a\delta T^{-\frac{1}{2}}e^{-c\frac{y^2}{T}},\\
|\partial_y^kM^0(t,y)|
&\le C_a\delta T^{-1}e^{-2c\frac{y^2}{T}},\\
|\partial_t^jR(t,y)|
&\le C_a\delta T^{-j}e^{-c\frac{y^2}{T}}.
\end{aligned}
\end{equation}
\item For all nonnegative integers $j,k$ with $j+k\le J+1$,
\begin{equation}\label{background-correction-estimates}
|\partial_t^j\partial_y^kn(t,y)|
\le C_a\delta T^{-j-\frac{3}{2}}e^{-c\frac{y^2}{T}}.
\end{equation}
\item For all nonnegative integers $j,k$ with $j+k\le J$, the momentum residual $F$ satisfies
\begin{equation}\label{residual-estimates}
|\partial_t^j\partial_y^kF(t,y)|
\le C_a\delta T^{-j-\frac{3}{2}}e^{-c\frac{y^2}{T}},\qquad
\|\partial_t^jF(t)\|_{H^k}
\le C_a\delta T^{-j-\frac{5}{4}},
\end{equation}
and consequently,
\begin{equation}\label{residual-integrals}
\int_0^\infty\|F(t)\|_2\,dt
\le C_a\delta,\qquad
\int_0^\infty
\left(T\|F(t)\|_{H^{J-1}}^2+T^3\|F_t(t)\|_2^2\right)dt
\le C_a\delta^2.
\end{equation}
\end{enumerate}
\end{lemma}

\begin{proof}
When $\delta=0$, the profile $R$ reduces to $\rho_-$ and $\chi,M^0,n,F$ vanish identically, so all bounds hold trivially. We may therefore assume $0<\delta\le1$. Fix $L>0$ such that the support of $a-a_\infty$ is contained in $[-L,L]$, and set $c=a_\infty/(64C_p)$ so that \eqref{similarity-bounds} holds with the Gaussian weight $\exp(-8cz^2/T)$. By \eqref{harmonic} and \eqref{phase-bound},
\[
|z(y)-\chi(t)-y|\le3B,
\qquad
(z(y)-\chi(t))^2\ge\frac{y^2}{2}-9B^2,
\qquad
e^{-8c\frac{(z(y)-\chi(t))^2}{T}}
\le e^{72cB^2}e^{-4c\frac{y^2}{T}}.
\]

Applying the chain rule to $R(t,y)$ in \eqref{approximate} and using \eqref{similarity-bounds} and \eqref{phase-decay}, we obtain, for $1\le j\le J+1$ and for $j\ge0,k\ge1$ with $j+k\le J+1$, respectively,
\begin{equation}\label{background-density-bounds}
|\partial_t^jR|
\le C_a\delta T^{-j}e^{-4c\frac{y^2}{T}},\qquad
|\partial_t^j\partial_y^kR|
\le C_a\delta T^{-j-\frac{1}{2}}e^{-4c\frac{y^2}{T}}.
\end{equation}
Similarly, for all nonnegative integers $j,h$ with $j+h\le J+1$, we have
\begin{equation}\label{background-composition-bounds}
\left|
\partial_t^j\partial_y^h
\bigl(R^0_t(t,z(y)-\chi(t))\bigr)
\right|
\le C_a\delta T^{-j-1}e^{-4c\frac{y^2}{T}},\qquad
\left|
\partial_t^j\partial_y^h
\bigl(R^0_z(t,z(y)-\chi(t))\bigr)
\right|
\le C_a\delta T^{-j-\frac{1}{2}}e^{-4c\frac{y^2}{T}},
\end{equation}
while on the compact interval $|y|\le L$, the localized estimate \eqref{localized} provides the extra decay factor
\begin{equation}\label{background-local-composition}
\left|
\partial_t^j\partial_y^h
\bigl(R^0_t(t,z(y)-\chi(t))\bigr)
\right|
\le C_a\delta T^{-j-\frac{3}{2}}.
\end{equation}
Differentiating $M^0$ in \eqref{approximate} and using the relation
\[
(M^0)_y=-z'(y)R^0_t(t,z(y)-\chi(t))
\]
together with \eqref{background-composition-bounds}, we also obtain, for $0\le j\le J+1$ and for $k\ge1,j+k\le J+1$,
\begin{equation}\label{background-darcy-bounds}
|\partial_t^jM^0|
\le C_a\delta T^{-j-\frac{1}{2}}e^{-4c\frac{y^2}{T}},\qquad
|\partial_t^j\partial_y^kM^0|
\le C_a\delta T^{-j-1}e^{-4c\frac{y^2}{T}}.
\end{equation}
Combining \eqref{background-density-bounds} and \eqref{background-darcy-bounds} immediately yields \eqref{background-profile-estimates}.

To prove \eqref{background-correction-estimates}, let $\eta_L$ denote the indicator function of $[-L,L]$. Since $1-z'$ is supported in $[-L,L]$, combining \eqref{Darcy}, \eqref{phase-decay}, \eqref{background-composition-bounds}, and \eqref{background-local-composition} shows that for $j+h\le J+1$,
\begin{equation}\label{background-defect-bound}
\left|
\partial_t^j\partial_y^h
\bigl(R_t+(M^0)_y\bigr)
\right|
\le C_a\delta
\left(
T^{-j-\frac{3}{2}}\eta_L(y)
+T^{-j-2}e^{-4c\frac{y^2}{T}}
\right).
\end{equation}
When $k\ge1$ and $j+k\le J+1$, differentiating \eqref{continuity-correction} in $y$ and using \eqref{background-defect-bound} implies
\[
|\partial_t^j\partial_y^kn|
=\left|\partial_t^j\partial_y^{k-1}\bigl(R_t+(M^0)_y\bigr)\right|
\le C_a\delta T^{-j-\frac{3}{2}}e^{-2c\frac{y^2}{T}}.
\]
When $k=0$ and $0\le j\le J+1$, integrating \eqref{background-defect-bound} over $\mathbb{R}$ gives
\[
\left\|
\partial_t^j\bigl(R_t+(M^0)_y\bigr)
\right\|_{L^1(\mathbb{R})}
\le C_a\delta
\left(T^{-j-\frac{3}{2}}+T^{-j-2}\sqrt T\right)\le C_a\delta T^{-j-\frac{3}{2}},
\]
which implies that for $|y|\le L$,
\[
|\partial_t^jn(t,y)|\le C_a\delta T^{-j-\frac{3}{2}}e^{-2c\frac{y^2}{T}}.
\]
On the exterior region $|y|>L$, where $z'(y)=1$, integrating \eqref{Darcy} from $\pm\infty$ to $y$ yields the explicit identity
\[
n(t,y)=\chi'(t)\bigl(R(t,y)-\rho_\pm\bigr),
\]
with $\rho_-$ for $y<-L$ and $\rho_+$ for $y>L$. Using the Gaussian tail bound and \eqref{background-density-bounds}, we have, for $0\le r\le J+1$ on the respective exterior half-lines,
\[
\frac{1}{\sqrt T}\int_{|y|}^\infty e^{-4c\frac{\eta^2}{T}}\,d\eta
\le C e^{-2c\frac{y^2}{T}},
\qquad
|\partial_t^r(R-\rho_\pm)|
\le C_a\delta T^{-r}e^{-2c\frac{y^2}{T}}.
\]
Applying Leibniz's rule and \eqref{phase-decay} therefore yields
\[
|\partial_t^jn|
\le
\sum_{\ell=0}^j\binom{j}{\ell}
|\chi^{(\ell+1)}|
\,|\partial_t^{j-\ell}(R-\rho_\pm)|\le C_a\delta T^{-j-\frac{3}{2}}e^{-2c\frac{y^2}{T}}
\]
for $|y|>L$ as well, completing the proof of \eqref{background-correction-estimates}.

Finally, since $M=M^0+n$, it follows from \eqref{background-correction-estimates} and \eqref{background-darcy-bounds} that
\begin{equation}\label{background-momentum-bounds}
|\partial_t^jM|
\le C_a\delta T^{-j-\frac{1}{2}}e^{-2c\frac{y^2}{T}},\qquad
|\partial_t^j\partial_y^kM|
\le C_a\delta T^{-j-1}e^{-2c\frac{y^2}{T}}
\end{equation}
for $0\le j\le J+1$ and $k\ge 1$, $j+k\le J+1$. Since $R\in K$ is bounded away from zero, \eqref{background-density-bounds} implies that for $r+k\le J+1$,
\[
\left|\partial_t^r\partial_y^k\bigl(R^{-1}\bigr)\right|
+\left|\partial_t^r\partial_y^k\bigl(R^{-2}\bigr)\right|
\le C_aT^{-r}.
\]
Expanding the convective derivative via
\[
\left(\frac{M^2}{R}\right)_y
=\frac{2MM_y}{R}-\frac{M^2R_y}{R^2}
\]
and applying Leibniz's rule with \eqref{background-density-bounds} and \eqref{background-momentum-bounds}, we obtain, for $j+k\le J$,
\[
\left|
\partial_t^j\partial_y^k
\left(\frac{M^2}{R}\right)_y
\right|
\le C_a(\delta^2+\delta^3)
T^{-j-\frac{3}{2}}e^{-2c\frac{y^2}{T}}\le C_a\delta^2
T^{-j-\frac{3}{2}}e^{-2c\frac{y^2}{T}},
\]
while \eqref{background-correction-estimates} and \eqref{background-momentum-bounds} give
\[
|\partial_t^j\partial_y^kM_t|
+|\partial_t^j\partial_y^k(an)|
\le C_a\delta T^{-j-\frac{3}{2}}e^{-2c\frac{y^2}{T}}.
\]
Combining these bounds in \eqref{residual} yields the pointwise estimate in \eqref{residual-estimates}. Integrating its square in $y$ gives
\[
\|\partial_t^jF\|_{H^k}^2
\le C_a\delta^2T^{-2j-3}
\int_{{\mathbb{R}}}e^{-2c\frac{y^2}{T}}\,dy\le C_a\delta^2T^{-2j-\frac{5}{2}},
\]
which proves the $H^k$ bound in \eqref{residual-estimates}. Integrating the resulting time-decay rates over $[0,\infty)$ then yields \eqref{residual-integrals}.
\end{proof}

\subsection{A priori estimates for the scalar correction}\label{subsec:scalar-correction}

We now turn to the scalar Cauchy problem \eqref{scalar} and derive uniform time-weighted a priori estimates on any finite time interval $[0,t_*]$. Set
\begin{equation}\label{perturbation-variables}
q=\phi_y,\qquad
v=\phi_t,\qquad
U=\frac{M}{R},\qquad
\bar u=\frac{M-v}{R+q},\qquad
(R+q)(\bar u-U)=-(v+Uq).
\end{equation}
Viewing the nonlinear flux $\Phi=\Phi(R,M,q,v)$ in \eqref{flux} as a function of $(R,M,q,v)$, its partial derivatives with respect to $q$ and $v$ are
\begin{equation}\label{flux-coefficients}
\alpha:=\Phi_q=p'(R+q)-\bar u^2,
\qquad
\beta:=\Phi_v=-2\bar u.
\end{equation}
Under \eqref{assumptions1} and \eqref{assumptions2}, whenever $R+q\in K$ and $\delta+\|q,v\|_\infty$ is sufficiently small, we have the uniform subsonic bound $\alpha\ge c_p/2>0$.

\begin{proposition}\label{apriori}
Assume that \eqref{assumptions1} and \eqref{assumptions2} hold. There exist constants $\varepsilon_0>0$ and $C_a>0$ such that if $\delta\leq\varepsilon_0$ and a classical solution $\phi$ of \eqref{scalar} on $[0,t_*]$ satisfies the bootstrap assumption
\begin{equation}\label{bootstrap}
\sup_{0\leq t\leq t_*}\|q(t),v(t)\|_{H^J}
\leq\varepsilon_0,
\end{equation}
then it obeys the time-weighted a priori estimate
\begin{equation}\label{endpoint}
\begin{aligned}
&\sup_{0\leq t\leq t_*}
\left\{
\|\phi\|_2^2+T\|q\|_2^2
+T^2\bigl(
\|v\|_{H^J}^2+\|v_t\|_{H^{J-1}}^2
+\|q_y\|_{H^{J-1}}^2
\bigr)
\right\}\\
&\quad+
\int_0^{t_*}
\left\{
\|q\|_2^2
+T\bigl(
\|v\|_{H^J}^2+\|q_y\|_{H^{J-1}}^2
\bigr)
+T^2\bigl(
\|v_t\|_{H^{J-1}}^2+\|v_y\|_{H^{J-1}}^2
\bigr)
\right\}dt
\leq C_a\delta^2.
\end{aligned}
\end{equation}
\end{proposition}

Before proving Proposition~\ref{apriori}, we note that $\Phi$ admits the algebraic decomposition
\begin{equation}\label{flux-expansion}
\Phi
=(p'(R)-U^2)q-2Uv
+\frac{(v+Uq)^2}{R+q}
+p(R+q)-p(R)-p'(R)q.
\end{equation}
For each integer $0\le j\le J$, denote the $j$-th time derivatives of $(q,v)$ by
\[
q_j=\partial_t^jq,\qquad v_j=\partial_t^jv,
\]
and for $1\le j\le J$, define the commutator
\begin{equation}\label{commutator}
\mathcal C_j
=\partial_t^j\Phi-\alpha q_j-\beta v_j.
\end{equation}
Differentiating \eqref{scalar} $j$ times in $t$ shows that $(q_j,v_j)$ satisfies the linearized system
\begin{equation}\label{differentiated-system}
(q_j)_t-(v_j)_y=0,\qquad
(v_j)_t-\partial_y(\alpha q_j+\beta v_j)+av_j
=\partial_t^jF+(\mathcal C_j)_y.
\end{equation}
The following lemma controls the commutators $\mathcal{C}_j$ and recovers the mixed space-time derivatives of $(q,v)$ in terms of the pure time derivatives $(q_\ell,v_\ell)$.

\begin{lemma}\label{closure}
Assume that \eqref{bootstrap} holds and set $\eta=\varepsilon_0+\delta$. For $\eta$ sufficiently small, the following bounds hold on $[0,t_*]$ with constants independent of $t_*$:
\begin{equation}\label{closure-commutator}
\begin{aligned}
\sum_{j=1}^J\|\mathcal C_j\|_{H^1}^2
&\le C_a\eta^2\sum_{\ell=1}^J\|q_\ell,v_\ell\|_2^2
+C_a\delta^2T^{-2}\|q,v\|_2^2\\
&\quad+C_a\eta^2
\left(
\sum_{j=1}^{J-1}
\|\partial_t^jF\|_{H^{J-1-j}}
\right)^2
+C_a\delta^2T^{-2}\|F\|_{H^{J-1}}^2,
\end{aligned}
\end{equation}
\begin{equation}\label{closure-mixed}
\sum_{\ell=1}^J\|q_\ell,v_\ell\|_{H^{J-\ell}}\le C_a\left(
\left(\sum_{\ell=1}^J\|q_\ell,v_\ell\|_2^2\right)^{\frac{1}{2}}+\frac{\delta}{T}\|q,v\|_2
+\sum_{j=1}^{J-1}\|\partial_t^jF\|_{H^{J-1-j}}
+\frac{\delta}{T}\|F\|_{H^{J-1}}
\right),
\end{equation}
and
\begin{equation}\label{closure-spatial}
\begin{aligned}
\|q_y\|_{H^{J-1}}+\|v\|_{H^J}
&\le C_a\Biggl(
\left(\sum_{\ell=1}^J\|q_\ell,v_\ell\|_2^2\right)^{\frac{1}{2}}
+\|v\|_2+\delta T^{-\frac{1}{2}}\|q\|_2\\
&\qquad\qquad+\|F\|_{H^{J-1}}
+\sum_{j=1}^{J-1}\|\partial_t^jF\|_{H^{J-1-j}}
\Biggr).
\end{aligned}
\end{equation}
\end{lemma}

\begin{proof}
The monotonicity of $R^0$ gives $\operatorname{dist}(R(t,y),\partial K)\ge d_K$. By \eqref{bootstrap} and the one-dimensional Sobolev embedding, we choose $\varepsilon_0$ so that
\[
\|q(t)\|_\infty\le C\varepsilon_0\le\frac{d_K}{4},
\qquad
\operatorname{dist}(R(t,y)+q(t,y),\partial K)\ge\frac{3d_K}{4}.
\]
Thus all flux derivatives are evaluated on a fixed compact subset of the admissible density interval. By \eqref{assumptions1}, \eqref{assumptions2}, Lemma~\ref{background-bounds}, and \eqref{flux-coefficients}, for $\eta=\varepsilon_0+\delta$ sufficiently small we obtain
\[
\|\bar u\|_{W^{J-1,\infty}}\le C_a\eta,\qquad
\alpha\ge c_p-C_a\eta^2\ge\frac{c_p}{2},\qquad
\|\alpha^{-1}\|_{W^{J-1,\infty}}
+\|\beta\|_{W^{J-1,\infty}}\le C_a.
\]
Throughout the proof, we repeatedly use the one-dimensional Moser product and multiplier estimates
\begin{equation}\label{closure-product-estimate}
\|fg\|_{H^m}
\le C_m\left(
\|f\|_\infty\|g\|_{H^m}
+\|g\|_\infty\|f\|_{H^m}
\right),\qquad
\|bf\|_{H^m}\le C_m\|b\|_{W^{m,\infty}}\|f\|_{H^m}.
\end{equation}

Since $\Phi(R,M,0,0)=0$, the fundamental theorem of calculus gives
\[
\Phi(R,M,q,v)
=\int_0^1\bigl[
\Phi_q(R,M,\theta q,\theta v)q
+\Phi_v(R,M,\theta q,\theta v)v
\bigr]\,d\theta,
\qquad
\|\Phi\|_{H^J}\le C_a\|q,v\|_{H^J}\le C_a\varepsilon_0.
\]
Suppose inductively for $1\le j\le J-1$ that
\[
\sum_{\ell=0}^j\|q_\ell,v_\ell\|_{H^{J-\ell}}\le1.
\]
Applying the chain rule, \eqref{closure-product-estimate}, \eqref{background-density-bounds}, and \eqref{background-momentum-bounds} yields
\[
\|\partial_t^j\Phi\|_{H^{J-j}}
\le C_a\sum_{\ell=0}^j\|q_\ell,v_\ell\|_{H^{J-\ell}},
\qquad 1\le j\le J-1.
\]
Using the differentiated relations
\[
q_{j+1}=\partial_yv_j,
\qquad
v_{j+1}=\partial_y\partial_t^j\Phi-av_j+\partial_t^jF,
\]
we obtain
\[
\begin{aligned}
\|q_{j+1},v_{j+1}\|_{H^{J-j-1}}
&\le C_a\left(
\|q_j,v_j\|_{H^{J-j}}
+\|\partial_t^j\Phi\|_{H^{J-j}}
\right)
+\|\partial_t^jF\|_{H^{J-j-1}}\\
&\le C_a\sum_{\ell=0}^j
\|q_\ell,v_\ell\|_{H^{J-\ell}}
+\|\partial_t^jF\|_{H^{J-j-1}}.
\end{aligned}
\]
Since the $j=0$ norm is bounded by $\varepsilon_0$ from \eqref{bootstrap} and the residual norms are bounded by $C_a\delta$ via \eqref{residual-estimates}, finite induction over $1\le j\le J$ combined with Sobolev embedding on $\mathbb{R}$ shows that for $\eta$ sufficiently small,
\begin{equation}\label{mixed-bootstrap}
\sum_{j=0}^J\|q_j,v_j\|_{H^{J-j}}
\le C_a\eta,\qquad\max_{0\le j\le J-1}\|q_j,v_j\|_\infty
\le C_a\eta.
\end{equation}

Next, expanding $\partial_y\Phi$ in \eqref{scalar} by the chain rule and noting $v_y=q_1$, we have
\begin{equation}\label{spatial-recovery}
v_y=q_1,
\qquad
\alpha q_y
=v_1-\beta q_1+av-F-\Phi_RR_y-\Phi_MM_y.
\end{equation}
Because $\Phi(R,M,0,0)=0$ identically in $(R,M)$, its partial derivatives satisfy
\begin{equation}\label{flux-vanishing}
\Phi_R(R,M,0,0)=\Phi_M(R,M,0,0)=0,
\qquad
\|\Phi_R\|_{H^m}+\|\Phi_M\|_{H^m}\le C_a\|q,v\|_{H^m}
\quad(0\le m\le J-1).
\end{equation}
Combined with Lemma~\ref{background-bounds}, this yields
\begin{equation}\label{background-flux-recovery}
\|\Phi_RR_y+\Phi_MM_y\|_{H^{J-1}}
\le C_a\delta T^{-\frac{1}{2}}\|q,v\|_{H^{J-1}}.
\end{equation}
Similarly, applying Leibniz's rule to $\partial_t^j\Phi$ in \eqref{commutator} gives, for $1\le j\le J$,
\begin{equation}\label{commutator-formula}
\mathcal C_j
=\Phi_R\partial_t^jR+\Phi_M\partial_t^jM
+\sum_{\ell=1}^{j-1}\binom{j-1}{\ell}
\partial_t^\ell(\Phi_R,\Phi_M,\alpha,\beta)
\cdot\partial_t^{j-\ell}(R,M,q,v).
\end{equation}
The chain rule gives
\[
\begin{aligned}
\mathcal C_1
&=\Phi_RR_t+\Phi_MM_t,\\
\mathcal C_2
&=\Phi_RR_{tt}+\Phi_MM_{tt}
+(\partial_t\Phi_R)R_t+(\partial_t\Phi_M)M_t
+\alpha_tq_t+\beta_tv_t.
\end{aligned}
\]
Thus the highest time derivatives cancel in $\mathcal C_J$, so its $H^1$ estimate in \eqref{commutator-recursion} does not require $(q_J,v_J)\in H^1$.

By \eqref{background-density-bounds} and \eqref{background-momentum-bounds}, for $1\le\ell\le J$ we have
\[
\|\partial_t^\ell R\|_{W^{J-\ell,\infty}}
+\|\partial_t^\ell M\|_{W^{J-\ell,\infty}}
\le C_a\delta T^{-1}.
\]
Using \eqref{flux-vanishing} for the terms without positive time derivatives of $(q,v)$, and applying \eqref{closure-product-estimate} and \eqref{mixed-bootstrap} to the remaining products, we obtain
\begin{equation}\label{commutator-mixed-recovery}
\|\mathcal C_j\|_{H^{J-j}}
\le C_a\eta
\sum_{\ell=1}^J\|q_\ell,v_\ell\|_{H^{J-\ell}}
+C_a\delta T^{-1}\|q,v\|_{H^{J-j}},
\qquad 1\le j\le J.
\end{equation}

Rewriting \eqref{differentiated-system} in solved form for the spatial derivatives of $(q_j,v_j)$ ($1\le j\le J-1$),
\begin{equation}\label{spatial-recursion}
(v_j)_y=q_{j+1},\qquad \alpha(q_j)_y
=v_{j+1}-\beta q_{j+1}+av_j
-\partial_t^jF-(\mathcal C_j)_y-\alpha_yq_j-\beta_yv_j,
\end{equation}
we see that for any integer $r\ge0$ with $j+r\le J-1$,
\begin{equation}\label{recovery-norm-recursion}
\|q_j,v_j\|_{H^{r+1}}
\le C_a\Bigl(
\|q_{j+1},v_{j+1}\|_{H^r}
+\|q_j,v_j\|_{H^r}+\|\partial_t^jF\|_{H^r}
+\|\mathcal C_j\|_{H^{r+1}}
\Bigr).
\end{equation}
Summing \eqref{recovery-norm-recursion} over $1\le j\le J-r-1$ for $0\le r\le J-2$ and inserting \eqref{commutator-mixed-recovery} gives
\[
\begin{aligned}
\sum_{j=1}^{J-r-1}\|q_j,v_j\|_{H^{r+1}}
&\le C_a\sum_{j=1}^{J-r}\|q_j,v_j\|_{H^r}
+C_a\sum_{j=1}^{J-1}\|\partial_t^jF\|_{H^{J-1-j}}+\frac{C_a\delta}{T}\|q,v\|_{H^{J-1}}\\
&\quad+C_a\eta\sum_{\ell=1}^J\|q_\ell,v_\ell\|_{H^{J-\ell}}.
\end{aligned}
\]
Iterating this inequality from $r=0$ to $r=J-2$ controls the mixed space-time norms for all $1\le j\le J$ in terms of the $L^2$ norms:
\begin{equation}\label{mixed-recovery-recursion}
\begin{aligned}
\sum_{\ell=1}^J\|q_\ell,v_\ell\|_{H^{J-\ell}}
&\le C_a\Biggl(
\left(\sum_{\ell=1}^J\|q_\ell,v_\ell\|_2^2\right)^{\frac{1}{2}}
+\delta T^{-1}\|q,v\|_{H^{J-1}}+\sum_{j=1}^{J-1}
\|\partial_t^jF\|_{H^{J-1-j}}
\Biggr)\\
&\quad+C_a\eta\sum_{\ell=1}^J\|q_\ell,v_\ell\|_{H^{J-\ell}}.
\end{aligned}
\end{equation}
Meanwhile, at the $j=0$ level, \eqref{spatial-recovery} and \eqref{background-flux-recovery} imply
\[
\begin{aligned}
\|v\|_{H^J}
&\le C\left(\|v\|_2+\|q_1\|_{H^{J-1}}\right),\\
\|q_y\|_{H^{J-1}}
&\le C_a\left(
\|q_1,v_1\|_{H^{J-1}}
+\|v\|_{H^{J-1}}
+\|F\|_{H^{J-1}}
\right)+C_a\delta T^{-\frac{1}{2}}\|q,v\|_{H^{J-1}}.
\end{aligned}
\]
Since $\|q\|_{H^{J-1}}$ is controlled by $\|q\|_2+\|q_y\|_{H^{J-2}}$ and $\delta\le\eta$, we obtain
\begin{equation}\label{zero-level-recovery-recursion}
\begin{aligned}
\|q_y\|_{H^{J-1}}+\|v\|_{H^J}
&\le C_a\Biggl(
\sum_{\ell=1}^J\|q_\ell,v_\ell\|_{H^{J-\ell}}
+\|v\|_2+\delta T^{-\frac{1}{2}}\|q\|_2+\|F\|_{H^{J-1}}
\Biggr)\\
&\quad+C_a\eta\left(
\|q_y\|_{H^{J-1}}+\|v\|_{H^J}
\right).
\end{aligned}
\end{equation}
Taking $\eta$ sufficiently small absorbs the last term on the right-hand side of \eqref{zero-level-recovery-recursion}. Substituting the resulting bound for $\|q,v\|_{H^{J-1}}$ into \eqref{mixed-recovery-recursion} and absorbing the small $\eta$-term establishes \eqref{closure-mixed}. Inserting \eqref{closure-mixed} back into \eqref{zero-level-recovery-recursion} then yields \eqref{closure-spatial}.

To prove \eqref{closure-commutator}, we estimate $\mathcal{C}_j$ in $H^1(\mathbb{R})$ for $1\le j\le J$. Applying \eqref{closure-product-estimate}, \eqref{mixed-bootstrap}, and \eqref{flux-vanishing} to \eqref{commutator-formula} yields
\begin{equation}\label{commutator-recursion}
\|\mathcal C_j\|_{H^1}
\le C_a\delta T^{-1}\|q,v\|_{H^1}
+C_a\eta\sum_{\ell=1}^{j-1}\|q_\ell,v_\ell\|_{H^1},
\qquad 1\le j\le J.
\end{equation}
From \eqref{spatial-recovery} and \eqref{spatial-recursion}, we have
\begin{equation}\label{zero-level-recovery}
\|q,v\|_{H^1}
\le C_a\left(
\|q_1,v_1\|_2+\|q,v\|_2+\|F\|_2
\right)
\end{equation}
and, for $1\le\ell\le J-1$,
\begin{equation}\label{positive-level-recovery}
\|q_\ell,v_\ell\|_{H^1}
\le C_a\Bigl(
\|q_{\ell+1},v_{\ell+1}\|_2
+\|q_\ell,v_\ell\|_2+\|\partial_t^\ell F\|_2
+\|\mathcal C_\ell\|_{H^1}
\Bigr).
\end{equation}
By finite induction on $\ell$ using \eqref{commutator-recursion}--\eqref{positive-level-recovery}, we obtain
\begin{equation}\label{one-spatial}
\|q_\ell,v_\ell\|_{H^1}
\le C_a\Biggl(
\sum_{m=1}^{\ell+1}\|q_m,v_m\|_2
+\delta T^{-1}\|q,v\|_2+\sum_{m=1}^{\ell}\|\partial_t^mF\|_2
+\delta T^{-1}\|F\|_2
\Biggr),
\qquad 1\le\ell\le J-1.
\end{equation}
Substituting \eqref{zero-level-recovery} and \eqref{one-spatial} into \eqref{commutator-recursion} and squaring both sides gives \eqref{closure-commutator}.
\end{proof}

\begin{proof}[Proof of Proposition~\ref{apriori}]
Let $(q,v)$ be a smooth solution of \eqref{scalar} on $[0,t_*]$ satisfying \eqref{bootstrap}. Choose the internal-energy function $H(r)$ such that $H''(r)=p'(r)/r$ and $rH'(r)-H(r)=p(r)$, and define the relative entropy functional
\begin{equation}\label{relative-energy}
\bar{E}(t)=\int_{\mathbb{R}}
\left\{\frac{1}{2}(R+q)|\bar u-U|^2
+H(R+q)-H(R)-H'(R)q\right\}dy\sim\|q,v\|_2^2,
\end{equation}
where we used the last relation in \eqref{perturbation-variables}. Differentiating \eqref{relative-energy} in time along \eqref{Euler1d} and the approximate system \eqref{exact-continuity}--\eqref{residual} yields
\begin{equation}\label{relative-identity}
\begin{aligned}
\bar{E}'+\int_{\mathbb{R}} a(R+q)|\bar u-U|^2\,dy
&=-\int_{\mathbb{R}} U_y\left\{(R+q)|\bar u-U|^2
+p(R+q)-p(R)-p'(R)q\right\}dy\\
&\quad+\int_{\mathbb{R}}\frac{F}{R}(v+Uq)\,dy.
\end{aligned}
\end{equation}
To obtain $L^2$ dissipation for $q$, we multiply \eqref{scalar} by $\phi$ and integrate by parts over $\mathbb{R}$ to find
\begin{equation*}\label{primitive-identity}
\frac{d}{dt}\int_{\mathbb{R}}\left(\phi v+\frac{a}{2}\phi^2\right)dy
+\int_{\mathbb{R}}\Phi q\,dy=\|v\|_2^2+\int_{\mathbb{R}} F\phi\,dy.
\end{equation*}
By Lemma~\ref{background-bounds} and \eqref{flux-expansion}, for $\delta$ and $\varepsilon_0$ sufficiently small we have
\[
\int_{\mathbb{R}}\Phi q\,dy\ge c\|q\|_2^2-C_a\|v\|_2^2.
\]
Fixing $\lambda>0$ sufficiently small, the combined baseline energy
\begin{equation*}\label{bottom-energy}
E_b(t):=\bar{E}(t)+\lambda\int_{\mathbb{R}}
\left(\phi v+\frac{a}{2}\phi^2\right)dy
\sim\|\phi\|_2^2+\|q,v\|_2^2
\end{equation*}
satisfies, for $\delta$ sufficiently small,
\begin{equation}\label{bottom-differential}
E_b'+c\left(\|q\|_2^2+\|v\|_2^2\right)
\leq C_a\|F\|_2^2+C_a\|F\|_2\|\phi\|_2.
\end{equation}
Since $\phi(0)=q(0)=0$ and $v(0)=n(0)$, \eqref{background-correction-estimates} implies that $E_b(0)$ is bounded by $C_a\delta^2$. Integrating \eqref{bottom-differential} over $[0,t]$ and applying \eqref{residual-integrals} together with Cauchy--Schwarz yields
\[
\sup_{0\le\tau\le t}E_b(\tau)
+c\int_0^t\left(\|q\|_2^2+\|v\|_2^2\right)d\tau\le C_a\delta^2
+C_a\delta
\left(\sup_{0\le\tau\le t}E_b(\tau)\right)^{\frac{1}{2}},
\]
and hence
\begin{equation}\label{bottom-bound}
\sup_{0\le\tau\le t}\bigl(\|\phi\|_2^2+\|q,v\|_2^2\bigr)
+\int_0^t\left(\|q\|_2^2+\|v\|_2^2\right)d\tau\leq C_a\delta^2.
\end{equation}

Next, we establish the first time-weighted bound. By Lemma~\ref{background-bounds} and \eqref{perturbation-variables}, we have
\[
T\left(\|U_y\|_\infty+\|U\|_\infty^2\right)
\le C_a(\delta+\delta^2),\qquad
T\int_{\mathbb{R}} a(R+q)|\bar u-U|^2\,dy
\ge cT\|v\|_2^2-C_a\delta^2\|q\|_2^2.
\]
Multiplying \eqref{relative-identity} by $T$ and using Cauchy--Schwarz gives
\[
\begin{aligned}
(T\bar{E})'+cT\|v\|_2^2
&\le C_a\|q,v\|_2^2
+C_aT\|F\|_2
\left(\|v\|_2+\|U\|_\infty\|q\|_2\right)\\
&\le\frac{c}{2}T\|v\|_2^2
+C_a\|q,v\|_2^2+C_aT\|F\|_2^2.
\end{aligned}
\]
Integrating in time and using \eqref{residual-integrals} and \eqref{bottom-bound}, we obtain
\begin{equation}\label{first-weight}
\sup_{0\le\tau\le t}T\|q,v\|_2^2
+\int_0^t T\|v\|_2^2\,d\tau\leq C_a\delta^2.
\end{equation}

We now derive the $T^2$-weighted higher-order energy bounds for $(q_j,v_j)$ ($1\le j\le J$). Multiplying the two equations in \eqref{differentiated-system} by $\alpha q_j$ and $v_j$, respectively, and integrating over $\mathbb{R}$ gives
\begin{equation}\label{time-energy-identity}
\frac{1}{2}\frac{d}{dt}\int_{\mathbb{R}}(\alpha q_j^2+v_j^2)\,dy
+\int_{\mathbb{R}} av_j^2\,dy
=\frac{1}{2}\int_{\mathbb{R}}\alpha_tq_j^2\,dy
+\frac{1}{2}\int_{\mathbb{R}}\beta_yv_j^2\,dy
+\int_{\mathbb{R}}[\partial_t^jF+(\mathcal C_j)_y]v_j\,dy.
\end{equation}
Similarly, testing the second equation in \eqref{differentiated-system} with $v_{j-1}$ and integrating by parts yields
\begin{equation}\label{time-primitive-identity}
\frac{d}{dt}\int_{\mathbb{R}}\left(v_{j-1}v_j+\frac{a}{2}v_{j-1}^2\right)dy
+\int_{\mathbb{R}}\alpha q_j^2\,dy=\|v_j\|_2^2-\int_{\mathbb{R}}\beta v_jq_j\,dy
-\int_{\mathbb{R}}\mathcal C_jq_j\,dy
+\int_{\mathbb{R}}(\partial_t^jF)v_{j-1}\,dy.
\end{equation}
Fix $\lambda>0$ small enough so that for $1\le j\le J$,
\begin{equation*}
\begin{gathered}
E_j:=\frac{1}{2}\int_{\mathbb{R}}(\alpha q_j^2+v_j^2)\,dy
+\lambda\int_{\mathbb{R}}\left(v_{j-1}v_j+\frac{a}{2}v_{j-1}^2\right)dy,\\
D_j:=\|q_j,v_j\|_2^2,
\qquad
E_j\sim D_j+\|v_{j-1}\|_2^2.
\end{gathered}
\end{equation*}
From Lemma~\ref{background-bounds}, \eqref{bootstrap}, and \eqref{flux-coefficients}, we have
\begin{equation}\label{coefficient-small}
\|q_t,v_t\|_\infty+\|\bar u\|_{W^{1,\infty}}+\|\bar u_t\|_\infty
\le C_a(\delta+\varepsilon_0),\qquad
|\alpha_t|_\infty+|\beta_y|_\infty+|\beta|_\infty
\leq C_a(\delta+\varepsilon_0).
\end{equation}
Taking \eqref{time-energy-identity} plus $\lambda$ times \eqref{time-primitive-identity}, using \eqref{coefficient-small} to absorb the coefficient-gradient integrals into the dissipation for $\delta+\varepsilon_0$ small, and applying Cauchy--Schwarz to the commutator and forcing terms, we arrive at
\begin{equation}\label{positive-differential}
E_j'+cD_j\leq C_a\|\mathcal C_j\|_{H^1}^2
+C_a\|\partial_t^jF\|_2^2
+C_a|(\partial_t^jF,v_{j-1})|.
\end{equation}

Set $w=t+t_0$, where $t_0\ge1$ is a large constant to be chosen shortly. Multiplying \eqref{positive-differential} by $w^2$ and summing over $1\le j\le J$ gives
\[
\begin{aligned}
\frac{d}{dt}\left(w^2\sum_{j=1}^JE_j\right)
+cw^2\sum_{j=1}^JD_j
&\le 2w\sum_{j=1}^JE_j
+C_aw^2\sum_{j=1}^J\|\mathcal C_j\|_{H^1}^2
+C_aw^2\sum_{j=1}^J\|\partial_t^jF\|_2^2\\
&\quad+C_aw^2\sum_{j=1}^J|(\partial_t^jF,v_{j-1})|.
\end{aligned}
\]
Using the norm equivalence for $E_j$, we can fix $t_0\ge 1$ large enough so that
\[
2w\sum_{j=1}^JE_j
\le\frac{c}{4}w^2\sum_{j=1}^JD_j
+C_aw\|v\|_2^2,
\]
where the last term is time-integrable by \eqref{first-weight}. For any $\theta>0$, Cauchy--Schwarz gives
\[
w^2|(F_t,v)|
\le\theta w\|v\|_2^2+C_{a,\theta}w^3\|F_t\|_2^2,\qquad
w^2|(\partial_t^jF,v_{j-1})|
\le\theta w^2D_{j-1}
+C_{a,\theta}w^2\|\partial_t^jF\|_2^2
\quad(2\le j\le J).
\]
Furthermore, by \eqref{residual-estimates}, \eqref{residual-integrals}, and $w\le t_0T$, the source integrals satisfy
\begin{equation}\label{positive-source-integrals}
\int_0^\infty
\Biggl(
w^3\|F_t\|_2^2
+w^2\sum_{j=1}^J\|\partial_t^jF\|_2^2
+w^2\left(
\sum_{j=1}^{J-1}
\|\partial_t^jF\|_{H^{J-1-j}}
\right)^2
+w^2T^{-2}\|F\|_{H^{J-1}}^2
\Biggr)dt
\le C_a\delta^2,
\end{equation}
which, combined with \eqref{closure-commutator} and \eqref{bottom-bound}, implies
\[
\int_0^t w^2\sum_{j=1}^J
\|\mathcal C_j\|_{H^1}^2\,d\tau
\le C_a\eta^2\int_0^t w^2\sum_{j=1}^JD_j\,d\tau
+C_a\delta^2.
\]
At $t=0$, repeating the finite-induction bound \eqref{mixed-bootstrap} with $q(0)=0$ and $v(0)=n(0)$ shows that the initial higher-order energy is bounded by $C_a\delta^2$. Choosing $\theta$ and $\eta$ sufficiently small and integrating the $w^2$-weighted inequality over $[0,t]$, we obtain
\begin{equation}\label{second-weight}
\sup_{0\le\tau\le t}T^2\sum_{j=1}^JE_j(\tau)
+\int_0^t T^2\sum_{j=1}^J\|q_j,v_j\|_2^2\,d\tau
\le C_a\delta^2.
\end{equation}
In particular, the equivalence $E_1\sim D_1+\|v\|_2^2$ and \eqref{second-weight} imply
\begin{equation*}\label{undifferentiated-v-second-weight}
\sup_{0\le\tau\le t}T^2\|v\|_2^2
\le C_a\sup_{0\le\tau\le t}T^2E_1(\tau)
\le C_a\delta^2,
\end{equation*}
whereas the integral $\int_0^tT\|v\|_2^2\,d\tau$ is controlled by \eqref{first-weight}. By \eqref{bottom-bound} and \eqref{first-weight}, the slowly decaying terms in \eqref{closure-spatial} and \eqref{closure-mixed} satisfy, respectively,
\begin{equation*}\label{recovery-time-weight-bookkeeping}
\begin{aligned}
&\sup_{0\le\tau\le t}T^2
\left(\delta T^{-\frac12}\|q\|_2\right)^2
+\int_0^tT
\left(\delta T^{-\frac12}\|q\|_2\right)^2\,d\tau
=
\delta^2\left(
\sup_{0\le\tau\le t}T\|q\|_2^2
+\int_0^t\|q\|_2^2\,d\tau
\right)
\le C_a\delta^4,\\
&\sup_{0\le\tau\le t}T^2
\left(\delta T^{-1}\|q,v\|_2\right)^2
+\int_0^tT^2
\left(\delta T^{-1}\|q,v\|_2\right)^2\,d\tau
=
\delta^2\left(
\sup_{0\le\tau\le t}\|q,v\|_2^2
+\int_0^t\|q,v\|_2^2\,d\tau
\right)
\le C_a\delta^4.
\end{aligned}
\end{equation*}
The residual terms are controlled by \eqref{residual-estimates}, \eqref{residual-integrals} and \eqref{positive-source-integrals}. Since $v_t=v_1$ and $v_y=q_1$, we obtain \eqref{endpoint} from \eqref{closure-spatial}, \eqref{closure-mixed}, the preceding estimates, and \eqref{bottom-bound},
\eqref{first-weight} and \eqref{second-weight}.
\end{proof}

\subsection{Global existence and proof of Theorem~\ref{wave-theorem}}\label{subsec:exact-wave-reconstruction}

Using the a priori estimate \eqref{endpoint}, we now establish global existence for the scalar problem \eqref{scalar} and derive time-integrability of the higher-order supremum norms of $(\phi_t,\phi_{yy})$, from which Theorem~\ref{wave-theorem} follows.

\begin{proposition}\label{prop:scalar-correction}
Assume that \eqref{assumptions1} and \eqref{assumptions2} hold. For $\delta\ge0$ sufficiently small, the scalar Cauchy problem \eqref{scalar} admits a unique global solution $\phi$ satisfying, for every $\tau>0$,
\[
\begin{aligned}
\phi
&\in C([0,\tau];H^{J+1}(\mathbb{R}))
\cap C^1([0,\tau];H^J(\mathbb{R}))
\cap C^2([0,\tau];H^{J-1}(\mathbb{R})),\\
(\phi_y,\phi_t)
&\in C([0,\tau];H^J(\mathbb{R}))
\cap C^1([0,\tau];H^{J-1}(\mathbb{R})).
\end{aligned}
\]
Moreover, $\phi$ satisfies \eqref{endpoint} with $t_*=\infty$ and obeys the time-integrability bound
\[
\int_0^\infty
\left(
\|\phi_t(t)\|_{W^{s+1,\infty}(\mathbb{R})}
+\|\phi_{yy}(t)\|_{W^{s,\infty}(\mathbb{R})}
\right)dt
\le C_a\delta.
\]
\end{proposition}

\begin{proof}
In terms of $(q,v)$ in \eqref{perturbation-variables}, the Cauchy problem \eqref{scalar} takes the first-order quasilinear form
\[
\left\{
\begin{aligned}
&q_t-v_y=0,\\
&v_t-\alpha q_y-\beta v_y+av
=F+\Phi_RR_y+\Phi_MM_y.
\end{aligned}
\right.
\]
The initial data $q(0)=0$ and $v(0)=n(0)$ satisfy $\|q(0),v(0)\|_{H^J}\le C_a\delta$ by \eqref{background-correction-estimates}. The positivity of $\alpha$ and Kato's local theory \cite{Kato} give a unique local solution. Integrating $v$ in time recovers $\phi$. Let $(a_\nu,p_\nu)$ be smooth approximations converging in the finite-order norms used above, with common positive lower bounds for $a_\nu$ and $p_\nu'$, a common interval containing $\operatorname{supp}(a_\nu-a_\infty)$, and uniform bounds in these norms. Construct the corresponding backgrounds, continuity corrections $n_\nu$, and residuals, and take
\[
\phi_\nu(0)=q_\nu(0)=0,
\qquad v_\nu(0)=n_\nu(0).
\]
For the smooth approximate solutions, Proposition~\ref{apriori} gives, on each interval satisfying \eqref{bootstrap},
\[
\sup_{0\le t\le t_*}
\|q_\nu(t),v_\nu(t)\|_{H^J}
\le C_a\delta,
\]
where $C_a$ is independent of $\nu$. Taking $\delta\le\varepsilon_0/(2C_a)$ closes the bootstrap and extends these solutions globally, with \eqref{endpoint} uniform in $\nu$.

The coefficient convergence and the profile and phase constructions give local convergence of the backgrounds. Together with the Gaussian bounds in \eqref{background-correction-estimates}, this yields $n_\nu(0)\to n(0)$ in $H^J(\mathbb{R})$. On each fixed finite time interval, the equations and uniform bounds give weak compactness in the energy spaces and strong local compactness at lower Sobolev order. Passing to the limit gives a solution with the original initial data, and weak lower semicontinuity preserves \eqref{endpoint}. Local uniqueness identifies the limit with the Kato solution, and the local theory gives the stated time continuity. Letting the time interval increase to $[0,\infty)$ and using monotone convergence for the nonnegative time integrals gives the global estimate \eqref{endpoint}.

By the one-dimensional Gagliardo--Nirenberg inequality, H\"older's inequality in time, and \eqref{endpoint}, we obtain, for $0\le k\le J-1$,
\begin{equation}\label{integrable-v}
\int_0^\infty\|\partial_y^kv(t)\|_\infty\,dt
\le C
\left(\sup_{t\ge0}T^2\|\partial_y^kv\|_2^2\right)^{\frac{1}{4}}
\left(\int_0^\infty T^2\|\partial_y^{k+1}v\|_2^2\,dt\right)^{\frac{1}{4}}
\left(\int_0^\infty T^{-\frac{4}{3}}\,dt\right)^{\frac{3}{4}}\le C_a\delta,
\end{equation}
and by Sobolev embedding and Cauchy--Schwarz in time,
\begin{equation}\label{integrable-v-derivatives}
\begin{aligned}
&\int_0^\infty
\left(
\|v_t\|_{W^{J-2,\infty}}
+\|v_y\|_{W^{J-2,\infty}}
\right)dt\\
&\quad\le C
\left(\int_0^\infty T^{-2}\,dt\right)^{\frac{1}{2}}
\left(
\int_0^\infty T^2
\left(
\|v_t\|_{H^{J-1}}^2+\|v_y\|_{H^{J-1}}^2
\right)dt
\right)^{\frac{1}{2}}
\le C_a\delta.
\end{aligned}
\end{equation}
Furthermore, \eqref{endpoint} gives the pointwise decay
\begin{equation}\label{q-pointwise}
\|q(t)\|_\infty
\le C\|q(t)\|_2^{\frac{1}{2}}\|q_y(t)\|_2^{\frac{1}{2}}
\le C_a\delta T^{-\frac{3}{4}}.
\end{equation}
To control $q_y$, we use \eqref{spatial-recovery} and \eqref{flux-vanishing}, which yield
\[
\|q_y\|_\infty
\le C_a\left(
\|v_t\|_\infty+\|v_y\|_\infty+\|v\|_\infty
+\|F\|_\infty
+\delta T^{-\frac{1}{2}}\|q\|_\infty
\right)
\]
and, after differentiating $m$ times in $y$ ($1\le m\le J-2$),
\[
\|\partial_y^mq_y\|_\infty
\le C_a\Bigl(
\|v_t\|_{W^{m,\infty}}
+\|v_y\|_{W^{m,\infty}}
+\|v\|_{W^{m,\infty}}
+\|F\|_{W^{m,\infty}}+\delta T^{-\frac{1}{2}}\|q\|_\infty
+\|q_y\|_{W^{m-1,\infty}}
\Bigr).
\]
By \eqref{residual-estimates} and \eqref{q-pointwise}, we have
\[
\int_0^\infty\|F\|_{W^{J-2,\infty}}\,dt\le C_a\delta,
\qquad
\delta T^{-\frac{1}{2}}\|q\|_\infty\le C_a\delta^2 T^{-\frac{5}{4}}.
\]
Finite induction over $0\le m\le J-2$ combined with \eqref{integrable-v} and \eqref{integrable-v-derivatives} therefore shows that
\begin{equation}\label{integrable-q}
\int_0^\infty
\left(
\|v(t)\|_{W^{J-1,\infty}}
+\|q_y(t)\|_{W^{J-2,\infty}}
\right)dt
\le C_a\delta.
\end{equation}
Recalling that $v=\phi_t$, $q_y=\phi_{yy}$, and $J=s+2$, we obtain the desired time-integrability bound.
\end{proof}

\begin{proof}[Proof of Theorem~\ref{wave-theorem}]
Let $\phi$ be the global solution from Proposition~\ref{prop:scalar-correction} and define $(\bar\rho,\bar m)$ by \eqref{reconstruction}. Then $(\bar\rho,\bar m)$ solves \eqref{Euler1d}--\eqref{natural-data} classically, takes density values in $K$, and approaches $(\rho_\pm,0)$ as $y\to\pm\infty$ since $q(t)$ and $v(t)$ belong to $H^1(\mathbb{R})$. Uniqueness follows from the standard uniqueness of classical solutions to symmetric hyperbolic systems.

For $J=s+2$, we define the nonnegative remainder $r(t)$ by
\begin{equation}\label{constructed-remainder-definition}
r(t)
=C_a\left(
\|q_y(t)\|_{W^{s,\infty}}
+\|v(t)\|_{W^{s+1,\infty}}
+\delta T^{-\frac{1}{2}}\|q(t)\|_\infty
\right),
\end{equation}
which satisfies \eqref{r-bound} by \eqref{endpoint}, \eqref{q-pointwise}, and \eqref{integrable-q}. Moreover, by Lemma~\ref{background-bounds}, $U=M/R$ satisfies
\[
|U(t,y)|\le C_a\delta T^{-\frac{1}{2}}e^{-c\frac{y^2}{T}},
\qquad
|\partial_y^k U(t,y)|\le C_a\delta T^{-1}e^{-2c\frac{y^2}{T}}
\quad(1\le k\le s+1).
\]
Using the last relation in \eqref{perturbation-variables}, we see that for $C_a$ chosen sufficiently large in \eqref{constructed-remainder-definition},
\[
\|\bar u(t)-U(t)\|_{W^{s+1,\infty}}
+\|q_y(t)\|_{W^{s,\infty}}
\le r(t).
\]
Combining this bound with $\bar\rho=R+q$ and \eqref{background-profile-estimates} establishes \eqref{exact-wave-bounds}. Finally, by \eqref{similarity-bounds}, \eqref{phase-decay}, and \eqref{q-pointwise},
\[
\begin{aligned}
\|\bar\rho(t,\cdot)-R^0(t,z(\cdot)-\chi_\infty)\|_\infty
&\le\|q(t)\|_\infty
+\|R^0_z(t,\cdot)\|_\infty|\chi(t)-\chi_\infty|\\
&\le C_a\delta
\left(T^{-\frac{3}{4}}+T^{-1}\right)
\le C_a\delta T^{-\frac{3}{4}},
\end{aligned}
\]
which proves \eqref{wave-asymptotic} and completes the proof of Theorem~\ref{wave-theorem}.
\end{proof}

\section{Global stability and strong convergence}\label{sec:stability}

In this section, we establish the global existence and strong asymptotic convergence of three-dimensional perturbations around the planar Euler wave, proving Theorem~\ref{stability} and Corollary~\ref{cor:diffusion-uniform}(i). Throughout this section, all spatial norms are taken over $\mathbb{R}^3$.

\subsection{Relative entropy and Gaussian-weighted estimates}\label{subsec:3d-relative}

We consider the three-dimensional perturbation system \eqref{3d-equations} on a time interval where the $H^s$ norm of $(\varphi,\psi)$ is bounded by $\varepsilon$, with $\varepsilon>0$ chosen small enough so that $\rho=\bar\rho+\varphi$ remains in the compact interval $K$. Note that the first equation of \eqref{3d-equations} can be written in conservative form as
\begin{equation}\label{conservative-perturbation}
\varphi_t+\operatorname{div}G=0,\qquad
G=(G_1,G_2,G_3):=\rho\psi+\bar u\varphi e_1.
\end{equation}
Using the convex entropy function $H(r)$ from \eqref{relative-energy}, we define the three-dimensional relative entropy functional
\begin{equation*}
E(t)
=\int_{\mathbb{R}^3}
\left\{
\frac{1}{2}\rho|\psi|^2
+H(\rho)-H(\bar\rho)-H'(\bar\rho)\varphi
\right\}dx\sim\|\varphi(t),\psi(t)\|_2^2.
\end{equation*}
Differating $E(t)$ in time along \eqref{Euler} and the planar background system \eqref{Euler1d} gives the exact identity
\begin{equation}\label{3d-relative-identity}
\frac{d}{dt}E
+\int_{\mathbb{R}^3} a(x_1)\rho|\psi|^2\,dx
=-\int_{\mathbb{R}^3}\bar u_{x_1}
\left\{
\rho\psi_1^2+p(\rho)-p(\bar\rho)-p'(\bar\rho)\varphi
\right\}dx.
\end{equation}
Using \eqref{exact-wave-bounds} for $|\bar u_{x_1}|$ together with the quadratic Taylor bound for the pressure difference, we obtain from \eqref{3d-relative-identity} that for $\delta$ sufficiently small,
\begin{equation}\label{3d-relative-bound}
\frac{d}{dt}E
+c\|\psi\|_2^2
\le C_a\delta\left\|T^{-\frac{1}{2}}e^{-c\frac{x_1^2}{T}}\varphi\right\|_2^2
+C_ar(t)E.
\end{equation}

To bound the Gaussian-weighted density integral on the right-hand side of \eqref{3d-relative-bound}, we follow the weighted multiplier method for diffusion waves and define
\begin{equation*}\label{b-definition}
b(t,x_1)=\int_{-\infty}^{x_1}T^{-\frac{1}{2}}e^{-c\frac{z^2}{T}}\,dz,
\qquad
\nu=\frac{1}{4c},
\end{equation*}
which satisfies
\[
0\le b(t,x_1)\le\sqrt{\frac{\pi}{c}},
\qquad
b_{x_1}=T^{-\frac{1}{2}}e^{-c\frac{x_1^2}{T}},
\qquad
b_t=\nu b_{x_1x_1}.
\]
Multiplying \eqref{conservative-perturbation} by $b^2\varphi$ and integrating by parts over $\mathbb{R}^3$ yields
\begin{equation}\label{Gaussian-identity}
\begin{aligned}
\nu\int_{\mathbb{R}^3} T^{-1}e^{-2c\frac{x_1^2}{T}}\varphi^2\,dx
&=-\frac{1}{2}\frac{d}{dt}\int_{\mathbb{R}^3} b^2\varphi^2\,dx
-2\nu\int_{\mathbb{R}^3} bT^{-\frac{1}{2}}e^{-c\frac{x_1^2}{T}}\varphi\,\varphi_{x_1}\,dx
+\int_{\mathbb{R}^3} b^2G\cdot\nabla\varphi\,dx\\
&\quad+2\int_{\mathbb{R}^3} bT^{-\frac{1}{2}}e^{-c\frac{x_1^2}{T}}\varphi G_1\,dx.
\end{aligned}
\end{equation}
Applying Young's inequality to the right-hand side of \eqref{Gaussian-identity} gives
\begin{equation}\label{eq:gaussian-young}
\frac{1}{2}\frac{d}{dt}\|b\varphi\|_2^2
+\frac{\nu}{2}
\left\|T^{-\frac{1}{2}}e^{-c\frac{x_1^2}{T}}\varphi\right\|_2^2
\le C_a\bigl(
\|\nabla\varphi\|_2^2
+\|G\|_2^2
\bigr).
\end{equation}
Integrating \eqref{eq:gaussian-young} over $[0,t]$ gives
\begin{equation}\label{Gaussian-general}
\int_0^t\left\|T^{-\frac{1}{2}}e^{-c\frac{x_1^2}{T}}\varphi\right\|_2^2d\tau
\le C\|\varphi_0\|_2^2
+C\int_0^t
\left(\|\nabla\varphi\|_2^2+\|G\|_2^2\right)d\tau.
\end{equation}
Moreover, since $\rho(t,x)\in K$ is uniformly bounded and $\bar u$ satisfies \eqref{exact-wave-bounds}, the flux $G$ in \eqref{conservative-perturbation} obeys
\begin{equation}\label{flux-time-integrability}
\begin{aligned}
\|G\|_2^2
&\le2\|\rho\|_\infty^2\|\psi\|_2^2
+2\|\bar u\varphi\|_2^2\\
&\le C_a\|\psi\|_2^2
+C_ar(t)^2\|\varphi\|_2^2
+C_a\delta^2
\left\|T^{-\frac{1}{2}}e^{-c\frac{x_1^2}{T}}\varphi\right\|_2^2.
\end{aligned}
\end{equation}
Substituting \eqref{flux-time-integrability} into \eqref{Gaussian-general} and absorbing the last term for $\delta$ sufficiently small yields
\begin{equation}\label{Gaussian-perturbation}
\int_0^t\left\|T^{-\frac{1}{2}}e^{-c\frac{x_1^2}{T}}\varphi\right\|_2^2d\tau
\le C_a\|\varphi_0\|_2^2
+C_a\int_0^t
\left(
\|\nabla\varphi\|_2^2+\|\psi\|_2^2
+r(\tau)^2\|\varphi\|_2^2
\right)d\tau.
\end{equation}

\subsection{Higher-order energy estimates}\label{subsec:3d-symmetric}

Notice that the perturbation system \eqref{3d-equations} is symmetrizable hyperbolic. For each derivative order $1\le k\le s$, we define the $k$-th order energy functional
\begin{equation*}
S_k(t)=\frac{1}{2}\sum_{|\mu|=k}\int_{\mathbb{R}^3}
\left\{
\frac{p'(\rho)}{\rho}|D^\mu\varphi|^2
+\rho|D^\mu\psi|^2
\right\}dx,
\qquad
D^\mu=\partial_{x_1}^{\mu_1}\partial_{x_2}^{\mu_2}\partial_{x_3}^{\mu_3}.
\end{equation*}
Because $a=a(x_1)$ depends only on $x_1$, the commutator $[D^\mu,a]\psi$ involves only lower-order derivatives of $\psi$:
\begin{equation*}
[D^\mu,a]\psi
=\sum_{j=1}^{\mu_1}\binom{\mu_1}{j}
(\partial_{x_1}^ja)D^{\mu-je_1}\psi.
\end{equation*}
Hence, by Young's inequality, for any $\zeta>0$ there exists $C_{a,k,\zeta}>0$ such that
\begin{equation}\label{damping-bound}
\left|
\int_{\mathbb{R}^3}\rho D^\mu\psi\cdot[D^\mu,a]\psi\,dx
\right|
\le\zeta\|\nabla^k\psi\|_2^2
+C_{a,k,\zeta}\|\psi\|_{H^{k-1}}^2.
\end{equation}

Applying $D^\mu$ ($0\le|\mu|\le s$) to \eqref{3d-equations} gives the differentiated system
\[
\left\{
\begin{aligned}
&(D^\mu\varphi)_t
+u\cdot\nabla D^\mu\varphi
+\rho\operatorname{div}D^\mu\psi
=f_\mu,\\
&(D^\mu\psi)_t
+u\cdot\nabla D^\mu\psi
+\frac{p'(\rho)}{\rho}\nabla D^\mu\varphi
+aD^\mu\psi
=g_\mu-[D^\mu,a]\psi,
\end{aligned}
\right.
\]
where the commutator and background interaction remainders $(f_\mu,g_\mu)$ are given by
\[
\begin{aligned}
f_\mu&=-[D^\mu,u]\cdot\nabla\varphi
-[D^\mu,\rho]\operatorname{div}\psi
-D^\mu(\psi_1\bar\rho_{x_1}+\varphi\bar u_{x_1}),\\
g_\mu&=-[D^\mu,u]\cdot\nabla\psi
-\left[D^\mu,\frac{p'(\rho)}{\rho}\right]\nabla\varphi
-D^\mu(\psi_1\bar u_{x_1}e_1)-D^\mu\left(
\left(
\frac{p'(\rho)}{\rho}
-\frac{p'(\bar\rho)}{\bar\rho}
\right)\bar\rho_{x_1}e_1
\right).
\end{aligned}
\]
Using the continuity equation to evaluate the material derivatives of $\rho$ and $p'(\rho)/\rho$, we multiply the differentiated equations by their respective symmetrizing factors, integrate over $\mathbb{R}^3$, and sum over $|\mu|=k$ ($1\le k\le s$) to find
\[
\begin{aligned}
&S_k'+\sum_{|\mu|=k}\int_{\mathbb{R}^3} a\rho|D^\mu\psi|^2\,dx\\
&\quad=\sum_{|\mu|=k}\int_{\mathbb{R}^3}\Biggl\{
\frac{p'(\rho)}{\rho}D^\mu\varphi f_\mu
+\rho D^\mu\psi\cdot g_\mu
-\rho D^\mu\psi\cdot[D^\mu,a]\psi+p''(\rho)
\left(\nabla\rho\cdot D^\mu\psi\right)D^\mu\varphi\\
&\qquad\qquad\quad+\frac{1}{2}
\left(
\frac{p'(\rho)}{\rho}
-\rho\left(\frac{p'(\rho)}{\rho}\right)'
\right)
(\operatorname{div}u)|D^\mu\varphi|^2
\Biggr\}dx\\
&\quad=:M_1+M_2+M_3+M_4+M_5.
\end{aligned}
\]

To estimate $M_1$ and $M_2$, we use the decompositions in \eqref{3d-perturbation}. When all $k=s$ derivatives hit $\bar\rho_{x_1}$ in the last term of $g_\mu$, the mean-value theorem and \eqref{exact-wave-bounds} yield
\[
\left\|
\left(
\frac{p'(\rho)}{\rho}
-\frac{p'(\bar\rho)}{\bar\rho}
\right)\partial_{x_1}^{s+1}\bar\rho
\right\|_2\le
C_a\delta
\left\|T^{-\frac{1}{2}}e^{-c\frac{x_1^2}{T}}\varphi\right\|_2
+C_ar(t)\|\varphi\|_2.
\]
For all remaining terms in $f_\mu$ and $g_\mu$, Moser-type commutator and product estimates in $H^s(\mathbb{R}^3)$ ($s\ge 4$) together with \eqref{exact-wave-bounds} give, for $1\le k\le s$,
\[
\begin{aligned}
\sum_{|\mu|=k}
\left(\|f_\mu\|_2+\|g_\mu\|_2\right)
&\le
C_{a,k}(\varepsilon+\delta)
\left(
\|\psi\|_{H^s}
+\|\nabla\varphi\|_{H^{s-1}}
\right)\\
&\quad+C_{a,k}\delta
\left\|T^{-\frac{1}{2}}e^{-c\frac{x_1^2}{T}}\varphi\right\|_2
+C_ar(t)\|\varphi,\psi\|_{H^s},
\end{aligned}
\]
and likewise for the lower-order sum over $|\mu|\le s-1$:
\begin{equation}\label{eq:fg-lower}
\begin{aligned}
\sum_{|\mu|\le s-1}
\left(\|f_\mu\|_2+\|g_\mu\|_2\right)
&\le C_a(\varepsilon+\delta)
\left(
\|\psi\|_{H^s}+\|\nabla\varphi\|_{H^{s-1}}
\right)\\
&\quad+C_a\delta
\left\|T^{-\frac{1}{2}}e^{-c\frac{x_1^2}{T}}\varphi\right\|_2
+C_ar(t)\|\varphi,\psi\|_{H^s}.
\end{aligned}
\end{equation}
Applying Young's inequality with an arbitrary $\theta>0$ to the Gaussian inner product therefore gives
\[
\begin{aligned}
|M_1|+|M_2|
&\le
\left(C_{a,k}(\varepsilon+\delta)+\theta\right)
\left(
\|\psi\|_{H^s}^2
+\|\nabla\varphi\|_{H^{s-1}}^2
\right)\\
&\quad+C_{a,k,\theta}\delta^2
\left\|T^{-\frac{1}{2}}e^{-c\frac{x_1^2}{T}}\varphi\right\|_2^2
+C_ar(t)\|\varphi,\psi\|_{H^s}^2.
\end{aligned}
\]
For $M_3$, we apply \eqref{damping-bound} with $\zeta>0$ fixed small enough to be absorbed by the left-hand damping term. For $M_4$ and $M_5$, Sobolev embedding and \eqref{exact-wave-bounds} yield
\[
\begin{aligned}
|M_4|+|M_5|
&\le
C_a\left(
\|\nabla\varphi\|_\infty
+\|\nabla\psi\|_\infty
+\|\bar\rho_{x_1}\|_\infty
+\|\bar u_{x_1}\|_\infty
\right)
\|\nabla^k(\varphi,\psi)\|_2^2\\
&\le
C_{a,k}(\varepsilon+\delta)
\left(
\|\psi\|_{H^s}^2
+\|\nabla\varphi\|_{H^{s-1}}^2
\right)
+C_ar(t)\|\varphi,\psi\|_{H^s}^2.
\end{aligned}
\]
Combining the bounds for $M_1,\ldots,M_5$, we conclude that for each $1\le k\le s$,
\begin{equation}\label{eq:Sk-bound}
\begin{aligned}
S_k'+c\|\nabla^k\psi\|_2^2
&\le
C_{a,k}\|\psi\|_{H^{k-1}}^2
+\left(C_{a,k}(\varepsilon+\delta)+\theta\right)
\left(
\|\psi\|_{H^s}^2
+\|\nabla\varphi\|_{H^{s-1}}^2
\right)\\
&\quad+C_{a,k,\theta}\delta^2
\left\|T^{-\frac{1}{2}}e^{-c\frac{x_1^2}{T}}\varphi\right\|_2^2
+C_ar(t)\|\varphi,\psi\|_{H^s}^2.
\end{aligned}
\end{equation}

\subsection{Dissipative interaction functional and global existence}\label{subsec:3d-global}

To recover dissipation for $\nabla\varphi$, we introduce the velocity--density interaction functional
\begin{equation}\label{interaction}
\mathcal{K}(t)=\sum_{|\mu|\le s-1}
\int_{\mathbb{R}^3} D^\mu\psi\cdot\nabla D^\mu\varphi\,dx.
\end{equation}
Differentiating \eqref{interaction} in time, substituting the differentiated perturbation system, and integrating by parts in the continuity equation give
\[
\begin{aligned}
\mathcal{K}'
+\sum_{|\mu|\le s-1}\int_{\mathbb{R}^3}
\frac{p'(\rho)}{\rho}|\nabla D^\mu\varphi|^2\,dx
&=\sum_{|\mu|\le s-1}\int_{\mathbb{R}^3}\Biggl\{
\rho|\operatorname{div}D^\mu\psi|^2-D^\mu(a\psi)\cdot\nabla D^\mu\varphi
+g_\mu\cdot\nabla D^\mu\varphi\\
&\qquad\qquad\quad-(\operatorname{div}D^\mu\psi)f_\mu+(\operatorname{div}u)
D^\mu\psi\cdot\nabla D^\mu\varphi\\
&\qquad\qquad\quad-\sum_{i,j=1}^3
D^\mu\psi_i(\partial_i u_j)
\partial_jD^\mu\varphi
\Biggr\}dx.
\end{aligned}
\]
Using \eqref{eq:fg-lower}, the uniform positivity of $p'(\rho)/\rho$, and Cauchy--Schwarz, we obtain, for $\varepsilon+\delta$ sufficiently small,
\begin{equation}\label{eq:K-bound}
\mathcal{K}'+c\|\nabla\varphi\|_{H^{s-1}}^2
\le C_a\|\psi\|_{H^s}^2
+C_a\delta^2\left\|T^{-\frac{1}{2}}e^{-c\frac{x_1^2}{T}}\varphi\right\|_2^2
+C_ar(t)\|\varphi,\psi\|_{H^s}^2.
\end{equation}

Now, to absorb the lower-order velocity norms on the right-hand side of \eqref{eq:Sk-bound}, we set $c_s=1$ and inductively choose descending positive weights $c_\ell$ ($0\le\ell<s$) such that
\[
c\,c_\ell
\ge4\sum_{k=\ell+1}^s C_{a,k}c_k
\quad(1\le\ell<s),
\qquad
c\,c_0
\ge4\sum_{k=1}^s C_{a,k}c_k.
\]
Taking the linear combination of \eqref{3d-relative-bound} with weight $c_0$ and \eqref{eq:Sk-bound} with weights $c_k$ ($1\le k\le s$) yields
\[
\begin{aligned}
&\frac{d}{dt}
\left(
c_0E+\sum_{k=1}^sc_kS_k
\right)
+c_a\|\psi\|_{H^s}^2\\
&\quad\le
C_a(\varepsilon+\delta+\theta)
\left(
\|\psi\|_{H^s}^2+\|\nabla\varphi\|_{H^{s-1}}^2
\right)
+C_{a,\theta}\delta\left\|T^{-\frac{1}{2}}e^{-c\frac{x_1^2}{T}}\varphi\right\|_2^2
+C_ar(t)
\left(
c_0E+\sum_{k=1}^sc_kS_k
\right).
\end{aligned}
\]
Since $\mathcal K$ is quadratically bounded in $H^s$,
choose $\kappa>0$ sufficiently small that
$\kappa C_a\le c_a/4$ and
\[
E_s(t):=c_0E(t)+\sum_{k=1}^sc_kS_k(t)
+\kappa\mathcal K(t)
\sim\|\varphi(t),\psi(t)\|_{H^s}^2.
\]
Choosing $\theta>0$ sufficiently small and then taking $\varepsilon+\delta$ sufficiently small, we add $\kappa$ times \eqref{eq:K-bound} to the weighted inequality to obtain
\begin{equation}\label{high-3d-energy}
E_s'
+c\left(
\|\psi\|_{H^s}^2
+\|\nabla\varphi\|_{H^{s-1}}^2
\right)
\le
C_a\delta
\left\|T^{-\frac12}e^{-c\frac{x_1^2}{T}}\varphi\right\|_2^2
+C_ar(t)E_s.
\end{equation}

Integrating \eqref{high-3d-energy} over $[0,t]$ and substituting \eqref{Gaussian-perturbation} for the Gaussian integral gives
\[
\begin{aligned}
&E_s(t)
+c\int_0^t
\left(
\|\psi\|_{H^s}^2+\|\nabla\varphi\|_{H^{s-1}}^2
\right)d\tau\\
&\quad\le E_s(0)+C_a\delta\|\varphi_0\|_2^2
+C_a\delta\int_0^t
\left(
\|\psi\|_2^2+\|\nabla\varphi\|_2^2
\right)d\tau
+C_a\int_0^t\bigl(r(\tau)+\delta r(\tau)^2\bigr)E_s(\tau)\,d\tau.
\end{aligned}
\]
Choosing $\delta$ sufficiently small to absorb the third term on the right-hand side into the left-hand dissipation, and applying Gronwall's inequality together with \eqref{r-bound}, we deduce that
\[
\sup_{0\le\tau\le t}E_s(\tau)
+\int_0^t
\left(
\|\psi\|_{H^s}^2
+\|\nabla\varphi\|_{H^{s-1}}^2
+\left\|T^{-\frac{1}{2}}e^{-c\frac{x_1^2}{T}}\varphi\right\|_2^2
\right)d\tau\le C_a\|\varphi_0,\psi_0\|_{H^s}^2.
\]
By Kato's local existence theorem \cite{Kato} and the standard bootstrap continuation argument, for initial data sufficiently small in $H^s$ the local classical solution extends globally in time and satisfies \eqref{3d-energy}.

\subsection{Strong convergence and proof of Theorem~\ref{stability}}\label{subsec:strong-convergence}

To prove the strong convergence \eqref{3d-convergence}, we first combine \eqref{high-3d-energy} and \eqref{eq:gaussian-young} into a single differential inequality.

\begin{lemma}\label{enhanced-energy-lemma}
There exist positive constants $\lambda,c_1,c_2,C_*$, depending only on the fixed background parameters, such that for $\delta$ sufficiently small, the modified energy functional satisfies
\begin{equation}\label{enhanced-energy-definition}
c_a\bigl(\|\varphi(t)\|_{H^s}^2+\|\psi(t)\|_{H^s}^2\bigr)
\le E_s(t)
+\frac{\lambda\delta}{2}\|b(t)\varphi(t)\|_2^2\le C_a
\bigl(\|\varphi(t)\|_{H^s}^2+\|\psi(t)\|_{H^s}^2\bigr)
\end{equation}
and
\begin{equation}\label{enhanced-energy-inequality}
\begin{aligned}
&\frac{d}{dt}
\left(
E_s(t)+\frac{\lambda\delta}{2}
\|b(t)\varphi(t)\|_2^2
\right)+c_1
\bigl(
\|\psi(t)\|_{H^s}^2
+\|\nabla\varphi(t)\|_{H^{s-1}}^2
\bigr)+c_2\delta
\left\|T^{-\frac{1}{2}}e^{-c\frac{x_1^2}{T}}
\varphi(t)\right\|_2^2\\
&\quad\le C_*\bigl(r(t)+\delta r(t)^2\bigr)
\left(
E_s(t)+\frac{\lambda\delta}{2}
\|b(t)\varphi(t)\|_2^2
\right).
\end{aligned}
\end{equation}
\end{lemma}

\begin{proof}
Substituting \eqref{flux-time-integrability} into \eqref{eq:gaussian-young} and taking $\delta$ sufficiently small yields
\begin{equation}\label{eq:weighted-bound}
\frac{1}{2}\frac{d}{dt}\|b\varphi\|_2^2
+\frac{\nu}{4}
\left\|T^{-\frac{1}{2}}e^{-c\frac{x_1^2}{T}}\varphi\right\|_2^2
\le C_{\mathrm g}
\bigl(
\|\psi\|_{H^s}^2
+\|\nabla\varphi\|_{H^{s-1}}^2
\bigr)
+C_{\mathrm g}r(t)^2E_s.
\end{equation}
Let $c_{\mathrm h}>0$ be the dissipation constant in \eqref{high-3d-energy} and $C_0>0$ a common upper bound for the right-hand constants in \eqref{high-3d-energy} and \eqref{eq:weighted-bound}. Choosing $\lambda>4C_0/\nu$ and then taking $\delta>0$ small enough so that $\lambda\delta C_0\le c_{\mathrm h}/2$, we add $\lambda\delta$ times \eqref{eq:weighted-bound} to \eqref{high-3d-energy} to obtain
\begin{equation}\label{eq:energy-combination}
\begin{aligned}
&\frac{d}{dt}
\left(
E_s+\frac{\lambda\delta}{2}\|b\varphi\|_2^2
\right)+
\bigl(c_{\mathrm h}-\lambda\delta C_0\bigr)
\bigl(
\|\psi\|_{H^s}^2
+\|\nabla\varphi\|_{H^{s-1}}^2
\bigr)\\
&\quad+\delta
\left(\frac{\lambda\nu}{4}-C_0\right)
\left\|T^{-\frac{1}{2}}e^{-c\frac{x_1^2}{T}}\varphi\right\|_2^2
\le\bigl(
C_0r(t)
+\lambda\delta C_0r(t)^2
\bigr)E_s.
\end{aligned}
\end{equation}
Since $b$ is uniformly bounded, the equivalence \eqref{enhanced-energy-definition} holds, and \eqref{eq:energy-combination} gives \eqref{enhanced-energy-inequality}.
\end{proof}

\begin{proof}[Proof of Theorem~\ref{stability}]
Global existence, uniqueness, and \eqref{3d-energy} were proved in Subsection~\ref{subsec:3d-global}; it remains to establish \eqref{3d-convergence}. By \eqref{r-bound}, the integrating factor
\begin{equation*}\label{eq:integrating-factor-bound}
\mu(t):=\exp\left(
-C_*\int_0^t
\bigl(r(\tau)+\delta r(\tau)^2\bigr)\,d\tau
\right)
\end{equation*}
satisfies $e^{-C\delta}\le\mu(t)\le 1$ for all $t\ge 0$. Multiplying \eqref{enhanced-energy-inequality} by $\mu(t)$ and integrating over $[t_0,t]$ ($t\ge t_0\ge 0$) gives
\begin{equation}\label{monotone-decay-energy}
\begin{aligned}
&\mu(t)\left(
E_s(t)+\frac{\lambda\delta}{2}
\|b(t)\varphi(t)\|_2^2
\right)
+c_1\int_{t_0}^t\mu(\tau)
\bigl(
\|\psi(\tau)\|_{H^s}^2
+\|\nabla\varphi(\tau)\|_{H^{s-1}}^2
\bigr)\,d\tau\\
&\quad+c_2\delta\int_{t_0}^t\mu(\tau)
\left\|(1+\tau)^{-\frac{1}{2}}e^{-c\frac{x_1^2}{1+\tau}}
\varphi(\tau)\right\|_2^2d\tau
\le\mu(t_0)\left(
E_s(t_0)+\frac{\lambda\delta}{2}
\|b(t_0)\varphi(t_0)\|_2^2
\right).
\end{aligned}
\end{equation}
In particular, the $\mu$-weighted energy functional in \eqref{monotone-decay-energy} is nonincreasing and nonnegative. Since $\mu(t)$ converges to a positive limit as $t\to\infty$, the limit
\begin{equation}\label{eq:energy-limit}
\lim_{t\to\infty}
\left(
E_s(t)+\frac{\lambda\delta}{2}
\|b(t)\varphi(t)\|_2^2
\right)
\in[0,\infty)
\end{equation}
exists. Moreover, integrating \eqref{flux-time-integrability} over $[0,\infty)$ and using \eqref{r-bound} and \eqref{3d-energy} gives
\begin{equation}\label{eq:flux-integral}
\int_0^\infty
\|G(t)\|_2^2\,dt
=\int_0^\infty
\|\rho\psi+\bar u\varphi e_1\|_2^2\,dt
\le C\bigl(\|\varphi_0\|_{H^s}^2+\|\psi_0\|_{H^s}^2\bigr)
<\infty,
\end{equation}
and the dissipation integral in \eqref{3d-energy} implies the existence of a sequence $t_j\in[j,j+1]$ such that
\begin{equation}\label{eq:dissipation-sequence}
\|\psi(t_j)\|_{H^s}^2
+\|\nabla\varphi(t_j)\|_{H^{s-1}}^2
\le2\int_j^{j+1}
\bigl(
\|\psi(t)\|_{H^s}^2
+\|\nabla\varphi(t)\|_{H^{s-1}}^2
\bigr)\,dt
\longrightarrow0
\qquad\text{as }j\to\infty.
\end{equation}

To show that the $L^2$ norm of $\varphi(t_j)$ vanishes as $j\to\infty$, for each $R>0$ let $\mathrm{P}_R$ denote the low-frequency Fourier projection onto $\{|\xi|\le R\}$. Applying $\mathrm{P}_R$ to \eqref{conservative-perturbation} and taking the $L^2(\mathbb{R}^3)$ inner product with the projected density gives
\begin{equation}\label{eq:low-frequency-identity}
\frac{1}{2}\frac{d}{dt}\|\mathrm{P}_R\varphi\|_2^2
=-\int_{\mathbb{R}^3} \mathrm{P}_R\varphi\,
\operatorname{div}\mathrm{P}_RG\,dx
=\int_{\mathbb{R}^3}
\mathrm{P}_RG\cdot\nabla\mathrm{P}_R\varphi\,dx
\le\|G\|_2\|\nabla\varphi\|_2.
\end{equation}
Integrating \eqref{eq:low-frequency-identity} over $[t_0,t]$ and applying Cauchy--Schwarz yields
\begin{equation}\label{low-frequency-convergence}
\|\mathrm{P}_R\varphi(t)\|_2^2
\le\|\mathrm{P}_R\varphi(t_0)\|_2^2+2
\left(
\int_{t_0}^\infty\|G(\tau)\|_2^2\,d\tau
\right)^{\frac{1}{2}}
\left(
\int_{t_0}^\infty\|\nabla\varphi(\tau)\|_2^2\,d\tau
\right)^{\frac{1}{2}}.
\end{equation}
Meanwhile, for the high-frequency component along the sequence $t_j$, Plancherel's theorem and \eqref{eq:dissipation-sequence} give, for any fixed $R>0$,
\begin{equation}\label{eq:high-frequency-sequence}
\|(I-\mathrm{P}_R)\varphi(t_j)\|_2^2
=\int_{|\xi|>R}|\widehat\varphi(t_j,\xi)|^2\,d\xi
\le R^{-2}\|\nabla\varphi(t_j)\|_2^2
\longrightarrow0
\qquad\text{as }j\to\infty.
\end{equation}
Combining \eqref{low-frequency-convergence} and \eqref{eq:high-frequency-sequence} via the orthogonal decomposition of $\varphi(t_j)$ into low and high frequencies, and letting first $j\to\infty$, then $R\downarrow0$ by dominated convergence, and finally $t_0\to\infty$ using \eqref{3d-energy} and \eqref{eq:flux-integral}, we obtain
\[
\begin{aligned}
0\le\limsup_{j\to\infty}\|\varphi(t_j)\|_2^2
&\le 2\lim_{t_0\to\infty}
\left(
\int_{t_0}^\infty\|G(\tau)\|_2^2\,d\tau
\right)^{\frac{1}{2}}
\left(
\int_{t_0}^\infty\|\nabla\varphi(\tau)\|_2^2\,d\tau
\right)^{\frac{1}{2}}
=0.
\end{aligned}
\]
Together with \eqref{eq:dissipation-sequence}, this implies that the $H^s$ norm of $(\varphi,\psi)$ vanishes along the sequence $t_j$. In view of \eqref{enhanced-energy-definition} and the existence of the full limit \eqref{eq:energy-limit}, we conclude that
\[
\lim_{t\to\infty}
\bigl(
\|\varphi(t)\|_{H^s}^2+\|\psi(t)\|_{H^s}^2
\bigr)=0,
\]
and the $L^p(\mathbb{R}^3)$ convergence ($2\le p\le\infty$) in \eqref{3d-convergence} follows immediately by Sobolev embedding and interpolation.
\end{proof}

\begin{proof}[Proof of Corollary~\ref{cor:diffusion-uniform}\textup{(i)}]
By the triangle inequality, \eqref{wave-asymptotic}, and \eqref{3d-convergence},
\[
\begin{aligned}
\|\rho(t,\cdot)-R^0(t,z(x_1)-\chi_\infty)\|_{L^\infty(\mathbb{R}^3)}
&\le\|\varphi(t)\|_{L^\infty(\mathbb{R}^3)}
+\|\bar\rho(t,\cdot)-R^0(t,z(\cdot)-\chi_\infty)\|_{L^\infty(\mathbb{R})}\\
&\le\|\varphi(t)\|_{L^\infty(\mathbb{R}^3)}
+C_a\delta T^{-\frac{3}{4}}
\longrightarrow0
\qquad\text{as }t\to\infty.
\end{aligned}
\]
\end{proof}

\section{Algebraic decay in \texorpdfstring{$\dot{H}^{-1}(\mathbb{R}^3)$}{H\^{}-1(R\^{}3)}}\label{sec:decay}

In this section, we establish the algebraic decay rates in Theorem~\ref{decay-theorem} and Corollary~\ref{cor:diffusion-uniform}(ii)--(iii) under the additional assumption that $\varphi_0$ belongs to $\dot{H}^{-1}(\mathbb{R}^3)$.

\subsection{Elliptic estimates for the variable-coefficient operator}\label{subsec:layered-elliptic}

To capture the negative Sobolev conservation structure in the presence of the non-constant damping coefficient $a(x_1)$, we introduce the divergence-form elliptic operator
\[
\mathcal A
=-\operatorname{div}\bigl(a(x_1)^{-1}\nabla\bigr).
\]
Recall that $\dot H^1(\mathbb{R}^3)$ is the completion of smooth compactly supported functions under the gradient $L^2$ norm, and $\dot H^{-1}(\mathbb{R}^3)$ is its dual with pairing $\langle f,v\rangle$. By \eqref{assumptions1}, the associated bilinear form is bounded and coercive on $\dot H^1(\mathbb{R}^3)$:
\[
\left|
\int_{\mathbb{R}^3}
a(x_1)^{-1}\nabla u\cdot\nabla v\,dx
\right|
\le a_0^{-1}\|\nabla u\|_2\|\nabla v\|_2,\qquad
\int_{\mathbb{R}^3}
a(x_1)^{-1}|\nabla v|^2\,dx
\ge a_1^{-1}\|\nabla v\|_2^2.
\]
By the Lax--Milgram theorem, for every $f\in\dot H^{-1}(\mathbb{R}^3)$ there exists a unique potential $\zeta=\mathcal A^{-1}f$ in $\dot H^1(\mathbb{R}^3)$ such that
\begin{equation}\label{elliptic-weak-definition}
\int_{\mathbb{R}^3}
a(x_1)^{-1}\nabla\zeta\cdot\nabla v\,dx
=\langle f,v\rangle
\qquad\text{for all }v\in\dot H^1(\mathbb{R}^3).
\end{equation}

\begin{lemma}\label{layered-elliptic-lemma}
Let $f\in\dot H^{-1}(\mathbb{R}^3)$ and $\zeta=\mathcal A^{-1}f$. Then
\begin{equation}\label{elliptic-negative-norm-equivalence}
a_0\|f\|_{\dot H^{-1}(\mathbb{R}^3)}^2
\le
\int_{\mathbb{R}^3}
a(x_1)^{-1}|\nabla\zeta|^2\,dx
\le
a_1\|f\|_{\dot H^{-1}(\mathbb{R}^3)}^2.
\end{equation}
If, in addition, $f\in L^2(\mathbb{R}^3)$, then the weighted gradient $a(x_1)^{-1}\nabla\zeta$ belongs to $H^1(\mathbb{R}^3)$ and satisfies
\begin{equation}\label{layered-elliptic-bound}
\begin{aligned}
\bigl\|a(x_1)^{-1}\nabla\zeta\bigr\|_{L^2(\mathbb{R}^3)}
&\le a_0^{-\frac{1}{2}}
\left(
\int_{\mathbb{R}^3}
a(x_1)^{-1}|\nabla\zeta|^2\,dx
\right)^{\frac{1}{2}},\\
\bigl\|\nabla
\bigl(a(x_1)^{-1}\nabla\zeta\bigr)
\bigr\|_{L^2(\mathbb{R}^3)}
&\le C\|f\|_{L^2(\mathbb{R}^3)}
+C\left(
\int_{\mathbb{R}^3}
a(x_1)^{-1}|\nabla\zeta|^2\,dx
\right)^{\frac{1}{4}}
\|f\|_{L^2(\mathbb{R}^3)}^{\frac{1}{2}},
\end{aligned}
\end{equation}
where $C>0$ depends only on $a_0$, $a_1$, and $\|a'/a^2\|_{L^2(\mathbb{R})}$. Furthermore, for every square-integrable vector field $V$ on $\mathbb{R}^3$,
\begin{equation}\label{elliptic-divergence-bound}
\bigl\|
a(x_1)^{-1}\nabla\mathcal A^{-1}
(-\operatorname{div}V)
\bigr\|_{L^2(\mathbb{R}^3)}
\le
\left(\frac{a_1}{a_0}\right)^{\frac{1}{2}}
\|V\|_{L^2(\mathbb{R}^3)}.
\end{equation}
\end{lemma}

\begin{proof}
Applying Cauchy--Schwarz to \eqref{elliptic-weak-definition} gives
\[
\|f\|_{\dot H^{-1}}^2
=\sup_{\|\nabla v\|_2=1}
\left|
\int_{\mathbb{R}^3}
a(x_1)^{-1}\nabla\zeta\cdot\nabla v\,dx
\right|^2
\le a_0^{-1}\int_{\mathbb{R}^3}a(x_1)^{-1}|\nabla\zeta|^2\,dx,
\]
and testing \eqref{elliptic-weak-definition} with $v=\zeta$ gives
\[
\int_{\mathbb{R}^3}a(x_1)^{-1}|\nabla\zeta|^2\,dx
\le\|f\|_{\dot H^{-1}}\|\nabla\zeta\|_2
\le a_1^{\frac{1}{2}}\|f\|_{\dot H^{-1}}
\left(\int_{\mathbb{R}^3}a(x_1)^{-1}|\nabla\zeta|^2\,dx\right)^{\frac{1}{2}},
\]
which proves \eqref{elliptic-negative-norm-equivalence}. The first inequality in \eqref{layered-elliptic-bound} follows immediately from the lower bound $a(x_1)\ge a_0$.

Now suppose $f\in L^2(\mathbb{R}^3)$. Since $a=a(x_1)$, transverse difference quotients commute with multiplication by $a$. For $j=2,3$ and $h\neq0$, the difference quotient
\[
D_{h,j}\zeta(x):=\frac{\zeta(x+he_j)-\zeta(x)}{h}
\]
belongs to $H^1(\mathbb{R}^3)$. Testing \eqref{elliptic-weak-definition} with $v=-D_{-h,j}D_{h,j}\zeta$ and using discrete integration by parts yields
\[
\frac{1}{a_1}\|\nabla D_{h,j}\zeta\|_2^2
\le\int_{\mathbb{R}^3}a(x_1)^{-1}|\nabla D_{h,j}\zeta|^2\,dx
=-\int_{\mathbb{R}^3}fD_{-h,j}D_{h,j}\zeta\,dx
\le\|f\|_2\|\nabla D_{h,j}\zeta\|_2,
\]
and hence $\|\nabla D_{h,j}\zeta\|_2$ is uniformly bounded by $a_1\|f\|_2$. Passing to the limit $h\to 0$ shows that for $j=2,3$,
\begin{equation}\label{eq:transverse-regularity}
\partial_j\zeta\in H^1(\mathbb{R}^3),
\qquad
\|\nabla\partial_j\zeta\|_{L^2(\mathbb{R}^3)}
\le a_1\|f\|_{L^2(\mathbb{R}^3)}.
\end{equation}
From the weak equation \eqref{elliptic-weak-definition}, the partial derivatives of the weighted gradient $a(x_1)^{-1}\nabla\zeta$ are given by
\[
\begin{aligned}
\partial_j\bigl(a(x_1)^{-1}\partial_k\zeta\bigr)
&=a(x_1)^{-1}\partial_j\partial_k\zeta
\quad(j=2,3,\ k=1,2,3),\\
\partial_1\bigl(a(x_1)^{-1}\partial_1\zeta\bigr)
&=-f-a(x_1)^{-1}\sum_{j=2}^3\partial_j^2\zeta,\\
\partial_1\bigl(a(x_1)^{-1}\partial_j\zeta\bigr)
&=a(x_1)^{-1}\partial_1\partial_j\zeta
-\frac{a'(x_1)}{a(x_1)^2}\partial_j\zeta
\quad(j=2,3).
\end{aligned}
\]
Consequently, \eqref{eq:transverse-regularity} implies
\[
\bigl\|\nabla\bigl(a(x_1)^{-1}\nabla\zeta\bigr)\bigr\|_2
\le C\|f\|_2
+\left(
\sum_{j=2}^3
\left\|\frac{a'(x_1)}{a(x_1)^2}\partial_j\zeta\right\|_2^2
\right)^{\frac{1}{2}}.
\]
To bound the last term, note from \eqref{eq:transverse-regularity} that for $j=2,3$, both $\partial_j\zeta$ and $\partial_1\partial_j\zeta$ belong to $L^2(\mathbb{R}^3)$, so the one-dimensional Gagliardo--Nirenberg inequality in $x_1$ gives
\begin{equation}\label{eq:hilbert-trace}
\begin{aligned}
\sup_{y\in\mathbb{R}}\sum_{j=2}^3
\|\partial_j\zeta(y,\cdot)\|_{L^2(\mathbb{R}^2)}^2
&\le 2\left(\sum_{j=2}^3\|\partial_j\zeta\|_2^2\right)^{\frac{1}{2}}
\left(\sum_{j=2}^3\|\partial_1\partial_j\zeta\|_2^2\right)^{\frac{1}{2}}\\
&\le 2\sqrt{2}\,a_1^{\frac{3}{2}}
\left(\int_{\mathbb{R}^3}a(x_1)^{-1}|\nabla\zeta|^2\,dx\right)^{\frac{1}{2}}
\|f\|_2.
\end{aligned}
\end{equation}
Integrating against $|a'/a^2|^2$ in $x_1$ and using \eqref{eq:hilbert-trace} gives
\[
\left(
\sum_{j=2}^3
\left\|\frac{a'(x_1)}{a(x_1)^2}\partial_j\zeta\right\|_2^2
\right)^{\frac{1}{2}}
\le\left\|\frac{a'}{a^2}\right\|_{L^2(\mathbb{R})}
\left(\sup_{y\in\mathbb{R}}\sum_{j=2}^3\|\partial_j\zeta(y,\cdot)\|_{L^2(\mathbb{R}^2)}^2\right)^{\frac{1}{2}},
\]
which establishes the second inequality in \eqref{layered-elliptic-bound}. Finally, for any square-integrable vector field $V$, duality gives
\[
\|-\operatorname{div}V\|_{\dot H^{-1}}\le\|V\|_2,
\]
and combining this with \eqref{elliptic-negative-norm-equivalence} and the first bound in \eqref{layered-elliptic-bound} proves \eqref{elliptic-divergence-bound}.
\end{proof}

\subsection{Negative Sobolev estimates and proof of Theorem~\ref{decay-theorem}}\label{subsec:negative-order-decay}

\begin{proof}[Proof of Theorem~\ref{decay-theorem}]
Integrating the conservative continuity equation \eqref{conservative-perturbation} over $[0,t]$ yields
\[
\varphi(t)=\varphi_0-\operatorname{div}\int_0^t G(\tau)\,d\tau,
\qquad
\zeta(t):=\mathcal A^{-1}\varphi(t),
\qquad
\zeta_t=\mathcal A^{-1}(-\operatorname{div}G).
\]
We first propagate the $\dot H^{-1}$ regularity of $\varphi$ on any finite interval $[0,t_*]$. By the continuity equation and duality,
\begin{equation*}\label{finite-time-negative-propagation}
\begin{aligned}
\|\varphi_t(t)\|_{\dot H^{-1}}
&\le\|G(t)\|_2
\le C\|\psi(t)\|_2+\|\bar u(t)\|_\infty\|\varphi(t)\|_2,\\
\sup_{0\le t\le t_*}\|\varphi(t)\|_{\dot H^{-1}}
&\le\|\varphi_0\|_{\dot H^{-1}}
+t_*^{\frac12}\left(\int_0^{t_*}\|G(t)\|_2^2\,dt\right)^{\frac12}.
\end{aligned}
\end{equation*}
Since $G\in C([0,t_*];L^2)$, we have
$\varphi\in C^1([0,t_*];\dot H^{-1})$.
Lemma~\ref{layered-elliptic-lemma}, together with the continuity equation, now implies that the weighted gradient $a^{-1}\nabla\zeta$ satisfies
\begin{equation}\label{potential-time-bound}
\|a^{-1}\nabla\zeta_t\|_2
\le C\|\rho\psi+\bar u\varphi e_1\|_2,\qquad
\frac{1}{2}\frac{d}{dt}\int_{\mathbb{R}^3} a^{-1}|\nabla\zeta|^2\,dx
=\langle\varphi_t,\zeta\rangle
=\int_{\mathbb{R}^3}(\rho\psi+\bar u\varphi e_1)\cdot\nabla\zeta\,dx.
\end{equation}

Next, subtracting the planar background momentum equation in \eqref{Euler1d} from the momentum equation in \eqref{Euler} yields the conservative momentum perturbation equation
\begin{equation}\label{conservative-momentum-difference}
\begin{aligned}
&\partial_t(\rho\psi+\bar u\varphi e_1)
+a(\rho\psi+\bar u\varphi e_1)
+\nabla\bigl(p(\rho)-p(\bar\rho)\bigr)\\
&\quad+\operatorname{div}\Bigl(
\rho\psi\otimes\psi
+\rho\bar u(e_1\otimes\psi+\psi\otimes e_1)
+\varphi\bar u^2e_1\otimes e_1
\Bigr)=0.
\end{aligned}
\end{equation}
Taking the $L^2(\mathbb{R}^3)$ inner product of \eqref{conservative-momentum-difference} with $a^{-1}\nabla\zeta$, integrating by parts, and using \eqref{potential-time-bound} to replace the damping inner product by the time derivative of the weighted potential energy, we obtain
\begin{equation}\label{negative-potential-identity}
\begin{aligned}
&\frac{d}{dt}\left(
\frac{1}{2}\int_{\mathbb{R}^3} a^{-1}|\nabla\zeta|^2\,dx
+\int_{\mathbb{R}^3}(\rho\psi+\bar u\varphi e_1)
\cdot a^{-1}\nabla\zeta\,dx
\right)
+\int_{\mathbb{R}^3}
\bigl(p(\rho)-p(\bar\rho)\bigr)\varphi\,dx\\
&\quad=\int_{\mathbb{R}^3}(\rho\psi+\bar u\varphi e_1)
\cdot a^{-1}\nabla\zeta_t\,dx\\
&\qquad+\int_{\mathbb{R}^3}\Bigl(
\rho\psi\otimes\psi
+\rho\bar u(e_1\otimes\psi+\psi\otimes e_1)
+\varphi\bar u^2e_1\otimes e_1
\Bigr):\nabla(a^{-1}\nabla\zeta)\,dx.
\end{aligned}
\end{equation}

Let us estimate each term in \eqref{negative-potential-identity}. On the left-hand side, since $\rho,\bar\rho\in K$, \eqref{diffusion-pressure-bounds} gives
\begin{equation}\label{potential-damping-pressure-identities}
\int_{\mathbb{R}^3}
\bigl(p(\rho)-p(\bar\rho)\bigr)\varphi\,dx
=\int_{\mathbb{R}^3}\!\int_0^1
p'(\bar\rho+\theta\varphi)
|\varphi|^2\,d\theta\,dx
\ge c_p\|\varphi\|_2^2.
\end{equation}
On the right-hand side, \eqref{r-bound} and \eqref{exact-wave-bounds} imply that $\bar u$ satisfies
\begin{equation}\label{background-velocity-integrable-powers}
\sup_{t\ge0}\|\bar u(t)\|_{L^\infty(\mathbb{R})}
\le C\delta,\qquad
\int_0^\infty\|\bar u(t)\|_{L^\infty(\mathbb{R})}^m\,dt
\le C\delta^m,
\qquad m=4,8,
\end{equation}
and hence \eqref{potential-time-bound} gives
\[
\left|
\int_{\mathbb{R}^3}(\rho\psi+\bar u\varphi e_1)
\cdot a^{-1}\nabla\zeta_t\,dx
\right|
\le C\|\rho\psi+\bar u\varphi e_1\|_2^2
\le C\|\psi\|_2^2+C\delta^2\|\varphi\|_2^2.
\]
To estimate the convective term in \eqref{negative-potential-identity}, we apply H\"older's inequality and the second estimate in \eqref{layered-elliptic-bound} with $f=\varphi$. By Young's inequality together with the uniform bounds from \eqref{3d-energy} and \eqref{background-velocity-integrable-powers}, we obtain, for every $\eta>0$,
\[
\begin{aligned}
&\left|
\int_{\mathbb{R}^3}
\Bigl(
\rho\psi\otimes\psi
+\rho\bar u(e_1\otimes\psi+\psi\otimes e_1)
+\varphi\bar u^2e_1\otimes e_1
\Bigr):\nabla(a^{-1}\nabla\zeta)\,dx
\right|\\
&\quad\le C\Bigl(
\bigl(\|\bar u\|_\infty+\|\psi\|_\infty\bigr)\|\psi\|_2
+\|\bar u\|_\infty^2\|\varphi\|_2
\Bigr)
\left(
\|\varphi\|_2
+\left(\int_{\mathbb{R}^3}a^{-1}|\nabla\zeta|^2\,dx\right)^{\frac{1}{4}}\|\varphi\|_2^{\frac{1}{2}}
\right)\\
&\quad\le \eta\|\varphi\|_2^2
+C_\eta\|\psi\|_2^2
+C_\eta\|\bar u\|_\infty^4\|\varphi\|_2^2
+C_\eta\Bigl(
\bigl(\|\bar u\|_\infty+\|\psi\|_\infty\bigr)^4
+\|\bar u\|_\infty^8
\Bigr)\int_{\mathbb{R}^3}a^{-1}|\nabla\zeta|^2\,dx.
\end{aligned}
\]
Fixing $\eta=c_p/4$ and choosing $\delta>0$ sufficiently small to absorb the remaining $\|\varphi\|_2^2$ terms, we deduce from \eqref{negative-potential-identity} and \eqref{potential-damping-pressure-identities} that
\begin{equation}\label{negative-potential-inequality}
\begin{aligned}
&\frac{d}{dt}\left(
\frac{1}{2}\int_{\mathbb{R}^3} a^{-1}|\nabla\zeta|^2\,dx
+\int_{\mathbb{R}^3}(\rho\psi+\bar u\varphi e_1)
\cdot a^{-1}\nabla\zeta\,dx
\right)
+\frac{c_p}{2}\|\varphi\|_2^2\\
&\quad\le C\|\psi\|_2^2
+C\Bigl(
\bigl(\|\bar u\|_\infty+\|\psi\|_\infty\bigr)^4
+\|\bar u\|_\infty^8
\Bigr)\int_{\mathbb{R}^3} a^{-1}|\nabla\zeta|^2\,dx,
\end{aligned}
\end{equation}
where Sobolev embedding, \eqref{3d-energy}, and \eqref{background-velocity-integrable-powers} ensure the time-integrability bound
\begin{equation}\label{negative-growth-coefficient-bound}
\int_0^\infty\Bigl(
\bigl(\|\bar u(t)\|_\infty+\|\psi(t)\|_\infty\bigr)^4
+\|\bar u(t)\|_\infty^8
\Bigr)dt
\le C\delta^4+C\int_0^\infty\|\psi(t)\|_{H^s}^2\,dt
\le C\bigl(\delta^4+\|\varphi_0,\psi_0\|_{H^s}^2\bigr).
\end{equation}

Now, since
\[
\left|
\int_{\mathbb{R}^3}(\rho\psi+\bar u\varphi e_1)
\cdot a^{-1}\nabla\zeta\,dx
\right|
\le\frac{1}{4}\int_{\mathbb{R}^3} a^{-1}|\nabla\zeta|^2\,dx
+CE_s,
\]
choosing $L>0$ sufficiently large ensures that the combined functional
\[
\mathcal{E}_{-1}(t):=L\left(
E_s(t)+\frac{\lambda\delta}{2}\|b(t)\varphi(t)\|_2^2
\right)
+\frac{1}{2}\int_{\mathbb{R}^3} a^{-1}|\nabla\zeta(t)|^2\,dx
+\int_{\mathbb{R}^3}(\rho\psi+\bar u\varphi e_1)
\cdot a^{-1}\nabla\zeta\,dx
\]
satisfies the norm equivalence
\begin{equation}\label{combined-negative-energy}
c\left(
\|\varphi\|_{H^s}^2+\|\psi\|_{H^s}^2
+\int_{\mathbb{R}^3} a^{-1}|\nabla\zeta|^2\,dx
\right)
\le\mathcal{E}_{-1}(t)
\le C\left(
\|\varphi\|_{H^s}^2+\|\psi\|_{H^s}^2
+\int_{\mathbb{R}^3} a^{-1}|\nabla\zeta|^2\,dx
\right),
\end{equation}
and adding \eqref{negative-potential-inequality} to $L$ times \eqref{enhanced-energy-inequality} gives
\[
\mathcal{E}_{-1}'(t)
+c\left(
\|\psi\|_{H^s}^2
+\|\nabla\varphi\|_{H^{s-1}}^2
+\|\varphi\|_2^2
\right)
\le C\Bigl(
r+\delta r^2
+\bigl(\|\bar u\|_\infty+\|\psi\|_\infty\bigr)^4
+\|\bar u\|_\infty^8
\Bigr)\mathcal{E}_{-1}(t).
\]
Applying Gronwall's inequality together with \eqref{r-bound}, \eqref{elliptic-negative-norm-equivalence}, \eqref{negative-growth-coefficient-bound}, and \eqref{combined-negative-energy} yields
\begin{equation}\label{negative-energy-integrability}
\begin{aligned}
&\sup_{t\ge0}\left(
E_s(t)
+\frac{\lambda\delta}{2}\|b(t)\varphi(t)\|_2^2
+\int_{\mathbb{R}^3} a^{-1}|\nabla\zeta(t)|^2\,dx
\right)\\
&\quad+\int_0^\infty\left(
\|\psi(t)\|_{H^s}^2
+\|\nabla\varphi(t)\|_{H^{s-1}}^2
+\|\varphi(t)\|_2^2
\right)dt
\le C\left(
\|\varphi_0\|_{H^s}^2
+\|\psi_0\|_{H^s}^2
+\|\varphi_0\|_{\dot H^{-1}}^2
\right),
\end{aligned}
\end{equation}
and consequently, by \eqref{enhanced-energy-definition},
\begin{equation}\label{full-energy-time-integrability}
\int_0^\infty
\left(
E_s(t)+\frac{\lambda\delta}{2}
\|b(t)\varphi(t)\|_2^2
\right)dt
\le C\left(
\|\varphi_0\|_{H^s}^2
+\|\psi_0\|_{H^s}^2
+\|\varphi_0\|_{\dot H^{-1}}^2
\right).
\end{equation}

Finally, using the monotonicity of the $\mu$-weighted energy from \eqref{monotone-decay-energy} on $[t/2,t]$ for $t\ge 1$, we obtain
\[
\begin{aligned}
t\left(
E_s(t)+\frac{\lambda\delta}{2}
\|b(t)\varphi(t)\|_2^2
\right)
&\le C\int_{\frac{t}{2}}^t
\left(
E_s(\tau)+\frac{\lambda\delta}{2}
\|b(\tau)\varphi(\tau)\|_2^2
\right)d\tau\\
&\le C\int_{\frac{t}{2}}^\infty
\left(
E_s(\tau)+\frac{\lambda\delta}{2}
\|b(\tau)\varphi(\tau)\|_2^2
\right)d\tau
\longrightarrow0
\end{aligned}
\]
as $t\to\infty$. Combined with \eqref{3d-energy} on $[0,1]$ and \eqref{full-energy-time-integrability}, this establishes both the decay rate \eqref{decay-rate} and the improved asymptotic relation in Theorem~\ref{decay-theorem}. Multiplying the integrating-factor form of \eqref{enhanced-energy-inequality} by $T$ and integrating by parts over $[0,t_*]$, where $0<t_*<\infty$, gives
\begin{equation*}\label{finite-time-weighted-dissipation}
\begin{aligned}
&(1+t_*)\mu(t_*)
\left(
E_s(t_*)+\frac{\lambda\delta}{2}
\|b(t_*)\varphi(t_*)\|_2^2
\right)+c_1\int_0^{t_*}(1+t)\mu(t)
\left(
\|\psi(t)\|_{H^s}^2
+\|\nabla\varphi(t)\|_{H^{s-1}}^2
\right)dt\\
&\le E_s(0)+\frac{\lambda\delta}{2}
\|b(0)\varphi_0\|_2^2
+\int_0^{t_*}\mu(t)
\left(
E_s(t)+\frac{\lambda\delta}{2}
\|b(t)\varphi(t)\|_2^2
\right)dt.
\end{aligned}
\end{equation*}
Dropping the nonnegative boundary term and using $0<c\le\mu(t)\le1$ and \eqref{full-energy-time-integrability}, we let $t_*\to\infty$ to obtain
\[
\int_0^\infty T
\left(
\|\psi(t)\|_{H^s}^2
+\|\nabla\varphi(t)\|_{H^{s-1}}^2
\right)dt
\le C\left(
\|\varphi_0\|_{H^s}^2
+\|\psi_0\|_{H^s}^2
+\|\varphi_0\|_{\dot{H}^{-1}}^2
\right),
\]
which, together with \eqref{elliptic-negative-norm-equivalence}, \eqref{decay-rate}, and \eqref{negative-energy-integrability}, completes the proof of \eqref{decay-energy-bound} and Theorem~\ref{decay-theorem}.
\end{proof}

\begin{proof}[Proof of Corollary~\ref{cor:diffusion-uniform}\textup{(ii)}]
By \eqref{wave-asymptotic}, \eqref{decay-rate}, and the Sobolev embedding of $H^s(\mathbb{R}^3)$ into $L^\infty(\mathbb{R}^3)$, we have
\[
\begin{aligned}
\|\rho(t,\cdot)-R^0(t,z(x_1)-\chi_\infty)\|_{L^\infty(\mathbb{R}^3)}
&\le\|\varphi(t)\|_{L^\infty(\mathbb{R}^3)}
+\|\bar\rho(t,\cdot)-R^0(t,z(\cdot)-\chi_\infty)\|_{L^\infty(\mathbb{R})}\\
&\le C\|\varphi(t),\psi(t)\|_{H^s}
+C_a\delta T^{-\frac{3}{4}}\\
&\le C_a\left(
\|\varphi_0,\psi_0\|_{H^s}^2
+\|\varphi_0\|_{\dot H^{-1}}^2
\right)^{\frac{1}{2}}T^{-\frac{1}{2}}
+C_a\delta T^{-\frac{3}{4}},
\end{aligned}
\]
and multiplying by $T^{\frac{1}{2}}$ yields
\[
T^{\frac{1}{2}}
\|\rho(t,\cdot)-R^0(t,z(x_1)-\chi_\infty)\|_{L^\infty(\mathbb{R}^3)}
\le CT^{\frac{1}{2}}\|\varphi(t),\psi(t)\|_{H^s}
+C_a\delta T^{-\frac{1}{4}}
\longrightarrow0
\qquad\text{as }t\to\infty.
\]
\end{proof}

\begin{proof}[Proof of Corollary~\ref{cor:diffusion-uniform}\textup{(iii)}]
Fix $L>0$. Since $z(y)-\chi_\infty$ is bounded on $[-L,L]$,
Taylor's formula and \eqref{diffusion-profile-bounds} give
\[
\sup_{|y|\le L}
\left|
R^0(t,z(y)-\chi_\infty)-\Theta(0)
-T^{-\frac12}\Theta'(0)(z(y)-\chi_\infty)
\right|
\le C_{a,L}\delta T^{-1}.
\]
Taking the supremum over $|x_1|\le L$ and
$x'\in\mathbb{R}^2$ and using part \textup{(ii)}, we obtain
\[
\begin{aligned}
&\sup\left|
T^{\frac12}\bigl(\rho(t,x)-\Theta(0)\bigr)
-\Theta'(0)\bigl(z(x_1)-\chi_\infty\bigr)
\right|\\
&\quad\le
T^{\frac12}
\|\rho(t,\cdot)-R^0(t,z(x_1)-\chi_\infty)\|_{L^\infty(\mathbb{R}^3)}
+C_{a,L}\delta T^{-\frac12}
\longrightarrow0.
\end{aligned}
\]
This proves \eqref{local-profile-expansion}. For the exact one-dimensional wave,
\eqref{wave-asymptotic} gives the same conclusion under Theorem~\ref{wave-theorem} alone, since
\[
\begin{aligned}
&\sup_{|y|\le L}
\left|
T^{\frac12}\bigl(\bar\rho(t,y)-\Theta(0)\bigr)
-\Theta'(0)\bigl(z(y)-\chi_\infty\bigr)
\right|\le
C_a\delta T^{-\frac14}
+C_{a,L}\delta T^{-\frac12}
\longrightarrow0.
\end{aligned}
\]
\end{proof}

\medskip
\noindent\textbf{Disclosure of AI assistance.}
The authors used OpenAI's ChatGPT to assist with language editing and the development and checking of mathematical arguments. The authors take full responsibility for all proofs and for the accuracy, originality, and integrity of the manuscript.

\phantomsection
\pdfbookmark[1]{References}{references}

\end{document}